\documentclass[a4paper,11pt]{article}

\usepackage[T1]{fontenc}
\usepackage[utf8]{inputenc}
\usepackage[italian,english]{babel}
\usepackage{microtype}
\usepackage{quoting}
\usepackage{amsthm, amsmath, amssymb, amscd, mathrsfs, mathtools} 

\usepackage[a4paper]{geometry}
\usepackage{booktabs, caption, graphicx} 
\usepackage{enumitem}
\usepackage[framemethod=default]{mdframed}
\usepackage{braket}
\usepackage{tikz-cd}
\usepackage{centernot}
\usepackage{fancyhdr}
\usepackage{emptypage}
\usepackage{esint}
\usepackage[english]{varioref}
\usepackage{dsfont}

\usepackage{hyperref}
\usepackage{cleveref}

\mathtoolsset{showonlyrefs=true}
\makeatletter
\let\paper@recordeqref\MT@newlabel
\renewcommand*{\MT@newlabel}[1]{%
  \paper@recordeqref{#1}%
  \paper@recordeqref{{#1}}%
}
\makeatother

\usepackage[backend=biber,style=alphabetic]{biblatex}
\usepackage{csquotes}
\global\mdfdefinestyle{exampledefault}{}

\usepackage{settings}

\AddToHook{env/theorem/begin}{\crefalias{proposition}{theorem}}
\AddToHook{env/lemma/begin}{\crefalias{proposition}{lemma}}

\title{Diffuse approximation of the Willmore energy via the Allen–Cahn first variation}
\date{}

\author{Mattia Freguglia and Marco Inversi}

\usepackage{url}
\usepackage{authblk}

\makeatletter
\newcommand{\addressa}[1]{\gdef\@addressa{#1}}
\newcommand{\emaila}[1]{\gdef\@emaila{\url{#1}}}

\newcommand{\addressb}[1]{\gdef\@addressb{#1}}
\newcommand{\emailb}[1]{\gdef\@emailb{\url{#1}}}

\newcommand{\@endstuff}{\par\vspace{\baselineskip}\noindent
\begin{tabular}{@{}l}\scshape\@addressa\\\textit{E-mail address:} \@emaila\end{tabular} 

\vspace{12pt} \noindent
\begin{tabular}{@{}l}\scshape\@addressb\\ \textit{E-mail address:} \@emailb\end{tabular}
}

\AtEndDocument{\@endstuff}

\makeatother

\addressa{Mattia Freguglia \\ Bocconi University --  Via Roentgen 1, 20136 Milan, Italy}
\emaila{mattia.freguglia@unibocconi.it}

\addressb{Marco Inversi \\ 
Max Planck Institute for Mathematics in the Sciences -- Inselstrasse 22, 04103 Leipzig, Germany}
\emailb{marco.inversi@mis.mpg.de}

\begin{document}

\maketitle

\begin{abstract}
In this paper, we establish a compactness theorem for sequences of solutions to the inhomogeneous Allen--Cahn equation with uniform bounds on the energy and the first~variation. We show subsequential convergence of the associated diffuse varifolds to an integral varifold with square-integrable generalized mean curvature. Our analysis applies in arbitrary space dimension. By extending the result of Röger--Schätzle in dimensions $n=2,3$ to higher dimensions, we answer a modified conjecture of De Giorgi.

\medskip

\noindent\textbf{Keywords.}
Gamma-convergence, integral varifolds, Allen--Cahn equation, Willmore energy. 

\smallskip

\noindent\textbf{Mathematics Subject Classification (2020).} 
49Q20, 49J45, 35B25.
\end{abstract}

\tableofcontents

\newpage

\section{Introduction}

For every $\eps>0$ and every open set $\Omega\subset\mathbb{R}^n$, the Allen--Cahn energy is defined by
\begin{equation}\label{eq:AC-energy}
  E_\eps(u,\Omega):=\int_\Omega\left(
    \frac{\eps}{2}|\nabla u|^2+\frac{W(u)}{\eps}
  \right)\,dx,
  \qquad W(s):=\frac{(1-s^2)^2}{4}, \qquad u\colon\Omega\to\mathbb{R}.
\end{equation}
In~\cite{AC79}, Allen and Cahn introduced this model to describe the
motion of interfaces in binary alloys. Because of the factor $1/\eps$
in front of the potential $W$, a uniform energy bound forces the
density $u$ to stay close to either $+1$ or $-1$ in most of $\Omega$
when $\eps$ is small. We expect the transition between the two phases
to take place in a layer of width comparable to $\eps$, since a thinner
layer would increase the gradient energy and a thicker one the potential
energy. At this scale, both terms in the integrand are of order $1/\eps$,
so the energy of the layer should be roughly proportional to the area
of the interface. This suggests that, as $\eps\to0$, minimizers of
$E_\eps$ should converge to configurations minimizing the interface area.

For bounded Lipschitz domains $\Omega$, this intuition was made precise
by Modica~\cite{Mod87}. He proved that minimizers $u_\eps$ of
$E_\eps$ among functions of zero mean
converge in $L^1(\Omega)$, up to a subsequence, to a function $u_0$
taking only the values $\pm1$. The set $E:=\{u_0=1\}$ minimizes perimeter in
$\Omega$ among all sets $F\subset\Omega$ with $|F|=|\Omega|/2$.
In particular, the reduced boundary $\partial^*E\cap\Omega$ is smooth
and has constant mean curvature $H_{\partial E}$. As subsequently proved
by Luckhaus and Modica~\cite{LM89}, the Lagrange multipliers
$\lambda_\eps\in\mathbb{R}$ associated with the minimizers satisfy the
Gibbs--Thomson relation
\begin{equation}\label{LM-relation}
  -\eps\Delta u_\eps+\frac{W'(u_\eps)}{\eps}
  =\lambda_\eps \to \frac{\sigma}{2}H_{\partial E},
  \qquad \sigma:=\int_{-1}^1\sqrt{2W(s)}\,ds.
\end{equation}

These results fit naturally into the framework of Gamma-convergence.
Indeed, by the celebrated theorem of Modica and Mortola~\cite{MM77},
$E_\eps$ Gamma-converges with respect to the $L^1$ topology to $\sigma$ times the area functional as $\eps\to0$. The notion of Gamma-convergence, introduced in~\cite{DF75},
is a type of variational convergence for functionals. It is particularly
useful in studying the asymptotic behavior of minima and minimizers.

However, minimization alone is generally not enough to construct
minimal hypersurfaces by this method. Indeed, there exist
smooth strictly convex domains $\Omega$ in which the mean curvature
$H_{\partial E}$ in~\eqref{LM-relation} is nonzero for every set $E$
minimizing perimeter under the constraint $|E|=|\Omega|/2$.
Likewise, for a generic metric on a closed manifold, no smooth closed
minimal hypersurface bisects the volume~\cite[Proposition~B.1]{MZ24}.

Therefore, to construct minimal hypersurfaces one needs to look beyond
minimizers. In their seminal work~\cite{HutTon}, Hutchinson and Tonegawa
proved that any family of critical points of $E_\eps$
(assuming only uniform bounds on the energy and the $L^\infty$-norm as
$\eps\to0$) converges, up to a subsequence and in a suitable sense,
to a ``generalized'' critical point of the area functional, namely a
stationary integral varifold (see Section~\ref{s:sp} and~\cite{Sim83} for the
definition).

Building on this result and the regularity theory in~\cite{Wic14,TW12},
Guaraco adapted the method to closed Riemannian $n$-manifolds and used
critical points of Morse index at most one to give an alternative proof
of the existence of a minimal hypersurface, smooth and embedded for
$3\leq n\leq7$ and with a small singular set in higher dimensions~\cite{Gua18}.

This shows that the Allen--Cahn regularization of area provides an
effective PDE-based alternative to classical methods for studying
central questions in minimal surface theory.

\smallskip

In this paper we ask whether the Willmore functional admits a similar
approximation. Since the Willmore energy is the squared $L^2$-norm of
the mean curvature, which represents the first variation of area, a
reasonable candidate is the squared $L^2$-norm of the first variation of
$E_\eps$, suitably rescaled. More precisely, for every $\eps>0$, we define
\[
  \widehat G_\eps(u,\Omega):=\frac{1}{\eps}\int_\Omega
  \bigg(\eps\Delta u-\frac{W'(u)}{\eps}\bigg)^2\,dx
\]
if $u\in H^2_{loc}(\Omega)$, and set $\widehat G_\eps(u,\Omega)=+\infty$
if $u\in L^1_{loc}(\Omega)\setminus H^2_{loc}(\Omega)$.

We can now make the previous question precise. It is closely
related to a conjecture of De~Giorgi~\cite[Conjecture~4]{DG91}
(we refer to Remark a) below for more details).

Let $n\geq2$ and let $E\subset\mathbb{R}^n$ be a smooth bounded open set.
Is it true that, for every bounded Lipschitz domain $\Omega\subset\mathbb{R}^n$, we have
\begin{equation} \label{eq:Gamma-limit}
  \Gamma(L^1(\Omega))-\lim_{\eps\to0}
    \bigl(E_\eps+\widehat G_\eps\bigr)(\chi_E,\Omega)
  =\sigma\int_{\partial E\cap\Omega}
    \bigl(1+|H_{\partial E}|^2\bigr)\,d\mathcal{H}^{n-1}\,?
\end{equation}
Here $\chi_E$ denotes the symmetrized characteristic function of $E$,
equal to $1$ in $E$ and to $-1$ outside $E$, and $\sigma$ is the
constant defined in~\eqref{LM-relation}.

For $n\in\{2,3\}$, this question was answered affirmatively by Röger
and Schätzle~\cite{RoSc06} (and independently by Nagase and
Tonegawa~\cite{NaTo07} for $n=2$). In view of the Modica--Mortola
theorem and the computation in~\cite{BP93}, which gives the upper bound
in every dimension, it remains only to prove the liminf inequality for
$\widehat{G}_\eps$ when $n\geq4$.

\smallskip

This is the main result of this paper.

\begin{theorem} \label{T: main theorem}
    Let $n \ge 2$ and let $E \subset \mathbb{R}^n$ be a smooth bounded open set. If $u_\eps \to \chi_E$ almost everywhere and the energies $E_\eps(u_\eps, \Omega)$ are uniformly bounded as $\eps \to 0^+$, then
\begin{equation} \label{eq:liminf-geometrico}
  \liminf_{\eps \to 0^+}
  \frac{1}{\eps} \int_{\Omega}
  \bigg(
    \eps \Delta u_\eps
    - \frac{W'(u_\eps)}{\eps}
  \bigg)^2 \, dx
  \ge
  \sigma \int_{\partial E \cap \Omega}
  |H_{\partial E}|^2 \, d\mathcal{H}^{n-1},
\end{equation}
where $\sigma$ is the constant defined in~\eqref{eq: sigma} and $\Omega$ is any
open subset of $\mathbb{R}^n$.
\end{theorem}

We point out that whenever $E_\varepsilon(u,\Omega)$ is finite, then $W'(u)\in L^1_{loc}(\Omega)$
since $|W'|\le C(1+W)$. Therefore, $\varepsilon\Delta u-\varepsilon^{-1}W'(u)$
defines a distribution in $\Omega$. If this distribution has no $L^2(\Omega)$ representative,
the integral on the left-hand side of~\eqref{eq:liminf-geometrico} is understood to be $+\infty$.

\smallskip

Since Gamma-limits are lower semicontinuous, a necessary condition
for~\eqref{eq:liminf-geometrico} is the lower semicontinuity of the
Willmore energy under $L^1$ convergence of smooth sets with uniformly
bounded perimeter. This property follows from a deep result of
Sch\"atzle~\cite{S09}.

We briefly recall his argument, as it highlights a difficulty shared by both problems. Suppose that smooth bounded open sets $E_j$ converge
in $L^1(\Omega)$ to a smooth bounded open set $E$ and have uniformly
bounded perimeters and Willmore energies.
By Allard's compactness theorem~\cite{All72}, the unit-density varifolds
associated with $\partial E_j\cap\Omega$ converge, up to a subsequence,
to an integral varifold $V$. Starting with a subsequence realizing the
liminf below and using the weak lower
semicontinuity of the $L^2$-norm, we obtain
\begin{equation}\label{eq:sharp-liminf}
  \int_\Omega |H_V|^2\,d\|V\|
  \leq\liminf_{j\to+\infty}
  \int_{\partial E_j\cap\Omega}|H_{\partial E_j}|^2\,d\mathcal H^{n-1}.
\end{equation}
The delicate point is to relate $H_V$ to the mean curvature of $\partial E$.
Indeed, $V$ may include parts of the boundaries that disappear in the
$L^1$ limit and may count parts of $\partial E$ more than once.

By lower semicontinuity of the perimeter, we have
$\|V\|\geq\mathcal H^{n-1}\llcorner \partial E\cap\Omega$.
This inequality, together with the integrality of $V$, allows us to use Schätzle’s locality theorem~\cite{S09} and deduce that the mean curvature of $V$ and that of $\partial E$ coincide $\mathcal{H}^{n-1}$-almost everywhere on $\partial E \cap \Omega$. As a consequence, the Willmore energy of $\partial E$ in $\Omega$ is bounded from above by the left-hand side of~\eqref{eq:sharp-liminf}. This use of locality is also crucial in~\cite{RoSc06}.

In our diffuse setting, a difficulty arises one step earlier.
We may assume that the liminf in~\eqref{eq:liminf-geometrico} is finite
and choose a sequence realizing it. By an approximation argument,
we may further assume that the functions $u_\eps$ are smooth.
For every $t\in(-1,1)$, the superlevel sets $\{u_\eps>t\}$ converge
to $E$ in $L^1_{loc}(\Omega)$. It is therefore tempting to repeat
the argument above with a suitable sequence of level sets.
It is unclear, however, how to select such a sequence with the area
and curvature bounds needed to apply Allard's compactness theorem.

The idea, dating back to~\cite{HutTon}, is to take a weighted average over all level sets. More precisely, given $u_\eps$ we define the associated diffuse varifold $V_\eps$ by the formula
\begin{equation}
  \label{eq:diffuse-varifold-intro}
    V_\eps(\varphi):=\int_{\mathbb R}\int_{\{u_\eps=t\}}
  \varphi\bigl(y,T_y\{u_\eps=t\}\bigr)\,\eps|\nabla u_\eps(y)|
  \,d\mathcal H^{n-1}(y)\,dt,\qquad
  \varphi\in C_c(\mathrm{Gr}_{n-1}(\Omega)),
\end{equation}
where $\mathrm{Gr}_{n-1}(\Omega)$ is the bundle of unoriented
$(n-1)$-planes over $\Omega$. We refer to Section~\ref{s:sp} for the definition
of varifolds and some of their properties.

By the coarea formula, the projection of $V_\eps$ onto $\Omega$ is
$\|V_\eps\|=\eps|\nabla u_\eps|^2\mathcal L^n$. Thus $V_\eps$ is not
rectifiable unless $V_\eps=0$, and we cannot apply Allard's compactness
theorem directly. The uniform bound on $E_\eps(u_\eps,\Omega)$ still gives
$V_\eps\rightharpoonup V$ as varifolds, up to a subsequence.

We show that, although the approximating varifolds are diffuse,
$\sigma^{-1}V$ is integral and $V$ has mean curvature in $L^2$ provided
that $\widehat G_\eps(u_\eps,\Omega)$ is uniformly bounded.

\smallskip
Our second main result is a diffuse version of Allard's compactness
theorem for $p=2$.

\begin{theorem} \label{T: main RS compactness}
Let $\Omega \subset \mathbb{R}^n$ be an open set, and let $\{\varepsilon_j\} \subset (0,+\infty)$ be an infinitesimal sequence. Suppose that $u_j \in H^2_{loc}(\Omega)$ and
\begin{equation} \label{eq:energy+variation bound}
  \sup_j \Big(
    E_{\varepsilon_j}(u_j,\Omega)
    + \widehat G_{\eps_j}(u_j,\Omega)
  \Big) < +\infty.
\end{equation}
Let $V_j$ be the diffuse varifold associated with $u_j$
as in~\eqref{eq:diffuse-varifold-intro}, and assume that $V_j \rightharpoonup V$ as varifolds. Then $\sigma^{-1}V$ is an $(n-1)$-rectifiable varifold with integer multiplicity.
Moreover, $V$ has generalized mean curvature $H_V \in L^2(\|V\|)$ satisfying
\begin{equation}\label{eq:mean-curvature-bound}
  \int_{\Omega} |H_V|^2 \, d\|V\|
  \le \liminf_{j \to +\infty}
  \widehat G_{\eps_j}(u_j,\Omega).
\end{equation}
\end{theorem}

We now outline the proof of Theorem~\ref{T: main RS compactness}. A crucial step in~\cite{HutTon,RoSc06,NaTo07} is to prove that the
discrepancy measures
\[
  \xi_\eps:=\left(\frac{\eps}{2}|\nabla u_\eps|^2
                 -\frac{W(u_\eps)}{\eps}\right)\mathcal L^n
\]
vanish locally in total variation as $\eps\to0$. This property is known
as \emph{equipartition of energy}, since the gradient and potential
contributions to the Allen--Cahn energy are asymptotically equal.

\smallskip

The following extension to arbitrary dimensions is essential to the
proof of Theorem~\ref{T: main RS compactness}. We will always
identify $\xi_\eps$ with its density.

\begin{theorem}\label{T:equipartition-intro}
Suppose that $E_\eps(u_\eps,\Omega)$ and $\widehat G_\eps(u_\eps,\Omega)$
are uniformly bounded as $\eps\to0$. Then
\[
  \xi_\eps\to0\quad\text{in }L^1(K)\qquad\text{for every }K\Subset\Omega.
\]
\end{theorem}

To see how equipartition enters the proof, it is instructive to compute
the first variation of~$V_\eps$ (we refer again to Section~\ref{s:sp} for the definition). For every
$X\in C_c^1(\Omega;\mathbb R^n)$ we have
\begin{equation} \label{eq: first variation formula diffuse}
  \delta V_\eps(X)=-\int_\Omega f_\eps\langle\nabla u_\eps,X\rangle\,dx
  +\int_\Omega \xi_\eps\operatorname{div}X\,dx,\qquad
  f_\eps:=-\eps\Delta u_\eps+\frac{W'(u_\eps)}{\eps}.
\end{equation}
Using Cauchy--Schwarz in the first term, the definition of $\widehat G_\eps$
and the vanishing of $\xi_\eps$ we deduce
\[
  |\delta V(X)|^2=\lim_{j\to+\infty}|\delta V_{\eps_j}(X)|^2\leq
  \Bigl(\liminf_{j\to+\infty}\widehat G_{\varepsilon_j}(u_j,\Omega)\Bigr)
  \int_\Omega |X|^2\,d\|V\|.
\]
It follows that $V$ has generalized mean curvature
$H_V\in L^2(\|V\|)$ satisfying~\eqref{eq:mean-curvature-bound}. Moreover, if $u_\eps\to\chi_E$ almost everywhere as in
Theorem~\ref{T: main theorem}, equipartition of the energy and the Modica--Mortola
theorem immediately give
$\|V\|\geq\sigma\mathcal H^{n-1}\llcorner \partial E\cap\Omega$. Therefore, once we have shown that $\sigma^{-1}V$ is integer
rectifiable, we can apply again Sch\"atzle's locality theorem
to complete the proof of~\eqref{eq:liminf-geometrico}.

\smallskip

Even the rectifiability of $V$ is far from obvious. Under the
bounds~\eqref{eq:energy+variation bound}, we first show that every
weak limit $\mu$ of the Allen--Cahn energy density measures
$\mu_\eps:=\|V_\eps\|-\xi_\eps$ has positive and finite
$(n-1)$-dimensional density at $\mu$-almost every point.
For critical points of $E_\eps$, Hutchinson and Tonegawa~\cite{HutTon}
proved positivity using a monotonicity formula for the energy
ratios $r^{1-n}\mu_\eps(B_r(x))$, similar to the area monotonicity
formula for minimal hypersurfaces.

In our setting, the derivative of the energy ratio contains an
additional term involving $f_\eps$. The difficulty arising in the analysis of this term is similar to those in the theory of 
$d$-varifolds $S$ with mean curvature $H_S\in L^p(\|S\|)$.
If $p>d$, then for every ball $B_R(x)\Subset\Omega$ the function
\[
  r\mapsto
  \left(\frac{\|S\|(B_r(x))}{r^d}\right)^{1/p}
  +\frac{\|H_S\|_{L^p(B_R(x))}}{p-d}\,r^{1-d/p}
\]
is nondecreasing on $(0,R)$~\cite{Sim83}. It follows that the
$d$-dimensional density of $\|S\|$ exists at every point of $\Omega$
and is upper semicontinuous.
In dimensions $n\geq4$, however, we have $2=p<d=n-1$, and the
argument used in~\cite{RoSc06} to control the forcing term no longer
applies.

Passing to the limit as $\eps\to0$ in the monotonicity formula with
error terms and using the differentiation theorem for measures, we
find that for $\mu$-almost every $x\in\Omega$ there exist $\Lambda_x\geq0$
and $r_x>0$ such that
\[
  r\mapsto e^{\sqrt{2\Lambda_x}\,r}\,\frac{\mu(B_r(x))}{r^{n-1}}
\]
is nondecreasing on $(0,r_x)$. This proves existence and finiteness of the $(n-1)$-dimensional density at every such point.

To rule out zero density, we look again at the monotonicity formula
for fixed $\eps$. At scales comparable to $\eps$, the error involves
$\xi_\eps^+/\eps$. A classical estimate of Chen~\cite[Theorem~3.6]{Chen96}
(see also~\cite{RoSc06} for an interior version) implies that
$\xi_\eps^+\to0$ in $L^1_{loc}(\Omega)$ as $\eps\to0$.
In Lemma~\ref{lem:quantitative-discrepancy}, we
improve on this qualitative result by showing that the rate of
convergence to zero of $\xi_\eps^+$ is $O(\eps)$. Using this quantitative estimate in the monotonicity formula with error terms, we prove that the
density of $\mu$ is positive $\mu$-almost everywhere.

The limiting inequality~\eqref{eq:extended-monotonicity-3}
we obtained for the density ratio of $\mu$ then implies that the
$L^1$-norm of the negative part of the discrepancy tends to zero
locally in $\Omega$, completing the proof of
Theorem~\ref{T:equipartition-intro}.
Thus $\|V\|=\mu$, and the first variation
estimate~\eqref{eq: first variation formula diffuse} gives
$H_V\in L^2(\|V\|)$. At this point we deduce from Allard's
rectifiability theorem~\cite[Theorem~5.5]{All72} that $V$ is rectifiable.

Finally, a blow-up argument reduces the proof of integrality to the
case of a plane with constant multiplicity $\theta$. On lines orthogonal
to the plane, we expect to see a number of one-dimensional transitions,
each contributing approximately $\sigma$ to the energy. To rule out the possibility that
averaging over these lines yields a noninteger multiple of $\sigma$,
we follow the strategy of Pigati and Stern~\cite{PS21}. We prove that the
energies of the slices converge strongly to $\theta$ in $L^1$ on a ball
in the plane. A one-dimensional analysis shows that, on a fixed positive
fraction of the lines, these energies approach integer multiples of
$\sigma$. It follows that $\theta\in\sigma\mathbb N$.

\paragraph{Further remarks.} We conclude this section with some comments.

\smallskip

\noindent a) In~\cite{DG91}, De~Giorgi introduced the following functionals
\[
  G_\eps(u,\Omega):=\int_\Omega
  \left(\eps\Delta u-\frac{W'(u)}{\eps}\right)^2\,d\mu_\eps,
  \qquad
  d\mu_\eps:=\left(\eps\frac{|\nabla u|^2}{2}
                    +\frac{W(u)}{\eps}\right)\,dx.
\]
Moreover, he conjectured that the Gamma-limit of $E_\eps+G_\eps$
coincides (up to positive constants) with the sum of the perimeter
and the Willmore functional, at least for smooth sets. The difference
between $G_\eps$ and $\widehat G_\eps$ lies in the fact that the measure
$\mu_\eps$ is replaced by $1/\eps$ times the Lebesgue measure.
In fact, for the recovery sequence considered in~\cite{BP93},
the density of $\mu_\eps$ is proportional to $1/\eps$ near $\partial E$,
whereas both its contribution and that of its first variation become
negligible away from the interface. Therefore, the two functionals were
expected to have the same asymptotic behavior. However, as shown by
Bellettini, Picenni and the first author in~\cite{BFP23}, the original
De~Giorgi conjecture does not hold with a positive constant multiplying
the Willmore energy. This result, together with our main theorem,
singles out the functionals $\widehat G_\eps$  as a natural choice for the diffuse approximation of the Willmore energy.

\smallskip
\noindent b) In the subcritical regime $p>n-1$, Nguyen and
Wang~\cite[Theorem~1.1]{NuWa23} proved some results in the spirit of
Theorems~\ref{T: main RS compactness} and~\ref{T:equipartition-intro}.
Under the uniform bounds
\[
  \int_\Omega \left(\frac{f_\eps}{\eps|\nabla u_\eps|}\right)^p
  \eps|\nabla u_\eps|^2\,dx\leq C,\qquad
  E_\eps(u_\eps,\Omega)\leq C,\qquad
  \|u_\eps\|_{L^\infty(\Omega)}\leq C,
\]
they obtained equipartition of energy and, up to a subsequence,
$V_\eps\rightharpoonup V$, where $\sigma^{-1}V$ is integral and has mean curvature
$H_V\in L^p(\|V\|)$. For $p=2$, the first bound reduces to
$\widehat G_\eps(u_\eps,\Omega)\leq C$. The difficulty in our
setting is precisely that $p=2$ is below the threshold $n-1$ when
$n\geq4$.

\smallskip
\noindent c) Fractional analogues of $\widehat G_\eps$ have also been
studied. For $s\in[3/4,1)$, Chan, together with the authors, proved
the corresponding Gamma-limsup inequality for smooth sets~\cite{CFI25}.
These results suggest that an analogue of Theorem~\ref{T: main theorem}
might hold in this range. For $s\in(0,3/4)$, however, Chan, Dipierro,
Valdinoci and the authors showed that, under the scaling they
considered, the Gamma-limit contains no curvature term~\cite{CDFIV26}.

\smallskip
\noindent d) Theorems~\ref{T: main RS compactness}
and~\ref{T:equipartition-intro} allow us to adapt Sato's
argument~\cite{Sat08}, which relied on the results of R\"oger
and Sch\"atzle~\cite{RoSc06} and was therefore restricted to
$n\in\{2,3\}$. This gives a short proof of Ilmanen's convergence
result~\cite{Ilm93} in every dimension $n\geq2$.
More precisely, for solutions of the parabolic Allen--Cahn equation
in $\mathbb R^n$ with uniformly bounded initial energy, the energy
density measures converge, up to a subsequence, to a Brakke flow.
The key point is to select times at which the discrepancy tends
to zero on the entire support of the test function.

\paragraph{Plan of the paper.} The paper is organized as follows. In \Cref{s:sp} we discuss the setting and some preliminaries. In \Cref{s:discr and rect} we establish the rectifiability of the varifold limit. This is based on a careful analysis of the discrepancy measure. In \Cref{s: integrality} we focus on the integrality of the varifold limit.
In \Cref{s: conclusion} we give detailed proofs of our main results \Cref{T: main theorem} and \Cref{T: main RS compactness}.

\paragraph{AI statement.} 

The authors began working on this problem in May 2026, during the first author’s visit to the Max Planck Institute for Mathematics in the Sciences in Leipzig. Throughout their investigation, the authors used OpenAI’s GPT-6 Astra to assist in exploring mathematical ideas, developing proofs, and revising the manuscript. All lines of argument pursued during the investigation have been independently reworked by the authors. The exposition of all ideas developed with AI assistance has been rewritten by the authors, who have maintained the same standards of mathematical rigor and clarity as their previous work.

\paragraph{Acknowledgments.} M.F. thanks Aria Halavati for drawing his attention to the Strong Constancy Lemma and to references~\cite{All86} and~\cite{DePDeRGh18}, and for suggesting that the lemma could be used to establish integrality of the limit. M.F. is funded by the European Union: the European Research Council (ERC), through StG “MAGNETIC”, project number: 101165368. Views and opinions expressed are those of the authors only and do not necessarily reflect those of the European Union or the European Research Council. Neither the European Union nor the granting authority can be held responsible for them. M.I. acknowledges the support of the CoScaRa grant  SZ 325/5-2. 

\section{Setting and preliminaries} \label{s:sp}

\paragraph{The Allen--Cahn equation. }For each $\eps > 0$, we consider the $\eps$-scaled inhomogeneous
Allen--Cahn equation, which is the Euler-Lagrange equation associated
with the energy functional~$E_\eps$. More precisely, we say that $(u,f) \in H^2_{loc}(\Omega) \times L^2_{loc}(\Omega)$
satisfies this equation if
\begin{equation}
  \label{eq:allen-cahn}
  \tag{$\mathrm{AC}_\eps$}
  -\eps \Delta u + \frac{W'(u)}{\eps} = f
  \qquad \text{almost everywhere in $\Omega$}.
\end{equation}
In particular, $W'(u) \in L^2_{\mathrm{loc}}(\Omega)$,
and~\eqref{eq:allen-cahn} also holds in the sense of distributions.

\smallskip

We now consider a particularly important solution
of~\eqref{eq:allen-cahn} on $\R$ with $\eps=1$ and $f=0$.
This is the one-dimensional optimal profile $q$, uniquely
characterized by
\begin{equation}
    \begin{cases}
        q'' - W'(q) =0 & \text{in }\R, 
        \\ q(0) =0, 
        \\ \lim_{s \to \pm \infty} q(s) = \pm 1. 
    \end{cases}
\end{equation}
For the quartic potential $W$ considered here, it turns out that $q(s) = \tanh ( s/\sqrt{2} )$. In particular, $q$ satisfies the following properties 
\begin{equation}
    \abs{q(s) - \text{sgn}(s)} + \abs{q'(s)} + \abs{q''(s)} \leq A e^{-B\abs{s}} \qquad s \in \R,  
\end{equation}
for some universal constants $A, B>0$. See e.g. \cite{BNN15}. We denote by $\sigma$ the total energy of $q$
    \begin{equation} \label{eq: sigma}
        \sigma : = \int_{\R} \bigg(\frac{\abs{q'(s)}^2}{2} + W(q(s)) \bigg) \, ds = \int_{-1}^1 \sqrt{2 W(s)} \, ds = \frac{2 \sqrt{2}}{3}. 
    \end{equation}

\paragraph{Varifolds. }Let $\Omega \subset \R^n$ be an open set. We denote by $\mathcal{M}_{loc}(\Omega; \R^N)$ the space of Radon measures on $\Omega$ with values in $\R^N$. Let $\Gr(n-1, n)$ be the collection of (unoriented) $(n-1)$-dimensional linear subspaces of $\R^n$. We often identify a vector space $T \in \Gr(n-1, n)$ with the orthogonal projection onto $T$, namely 
$$p_T = \textrm{Id} - \nu \otimes \nu, \qquad T = \text{Span}(\nu)^\perp, \, \abs{\nu} = 1. $$
We denote by $\mathbb{V}_{n-1}(\Omega)$ the space of $(n-1)$-dimensional varifolds on $\Omega$, namely nonnegative Radon measures on the Grassmannian bundle $\Gr_{n-1}(\Omega) = \Omega \times \Gr(n-1,n)$. The general theory of varifolds has been introduced by Allard in the seminal paper \cites{All72}. See also \cite{Sim83}. Here we recall few basic notions and facts. 

Let $\pi: \Gr_{n-1}(\Omega) \to \Omega$ be the projection map. For any $V \in \mathbb{V}_{n-1}(\Omega)$, we denote by $\norm{V} = \pi_{\#} V \in \mathcal{M}_{loc}(\Omega)$ the mass of $V$, where $\pi_{\#}$ is the push forward of Radon measures via $\pi$. By Riesz representation theorem, $V \in \mathbb{V}_{n-1}(\Omega)$ is uniquely determined by its action on $C_c(\Gr_{n-1}(\Omega))$. Weak convergence of varifolds is defined in duality with $C_c(\Gr_{n-1}(\Omega))$. The space $\mathbb{V}_{n-1}(\Omega)$ has good compactness properties. 

\begin{lemma} \label{L: compactness of varifolds}
Let $\{ V_j \} \subset \mathbb{V}_{n-1}(\Omega)$ such that $\sup_j \norm{V_j}(K) < \infty $ for any $K \Subset \Omega$. Then, up to subsequences, $V_j \weakto V$ weakly as varifolds, for some $V \in \mathbb{V}_{n-1}(\Omega)$. 
\end{lemma}

It is well known that the first variation of a varifold $V \in \mathbb{V}_{n-1}(\Omega)$ along a vector $X \in C^1_c(\Omega; \R^n)$ satisfies 
\begin{equation} \label{eq: formula first variation}
    \delta V(X) = \int_{\Gr_{n-1}(\Omega)} \div_T (X) \, d V,  
\end{equation}
where $\div_T(X)$ is the tangential divergence of $X$ with respect to $T$. More explicitly, given $T = \text{Span}(\nu)^\perp$ for some unit vector $\nu$, we have 
\begin{equation} \label{eq: formula orthogonal projection}
    \div_T (X) = p_T : \nabla X = (\textrm{Id} -\nu \otimes \nu ) : \nabla X. 
\end{equation}

We will often consider varifolds whose first variation is represented by a Radon measure. In particular, given $p \in [1, +\infty]$, we say that $V \in \mathbb{V}_{n-1}(\Omega)$ has \emph{generalized mean curvature in $L^p$} if $\delta V = H_V \norm{V}$ for some vector field $H_V: \Omega \to \R^n$ in $L^p(\norm{V}, \Omega)$. 

Let $\Sigma \subset \Omega$ be a countably $(n-1)$-rectifiable set\footnote{A set $\Sigma$ is countably $k$-rectifiable if $\Sigma = \bigcup_{i \in \N} f_i(E_i)$, where $f_i: \R^k \to \R^n$ are Lipschitz maps and $E_i \subset \R^k$ are Borel sets.} and let $\theta \in L^1_{loc}(\mathcal{H}^{n-1} \llcorner \Sigma)$ be a nonnegative function. We denote $v(\Sigma, \theta)$ the varifold defined as follows 
\begin{equation}
    \langle v(\Sigma, \theta) , \phi \rangle : = \int_{\Sigma} \phi(x, T_x \Sigma) \, \theta(x) \, d \mathcal{H}^{n-1}(x).  
\end{equation} 
Here $T_x \Sigma$ is the approximate tangent space to $\Sigma$ at $x$ and $\theta$ is called \emph{multiplicity function}. We say $V \in \mathbb{V}_{n-1} (\Omega)$ is \emph{rectifiable} if $V = v(\Sigma, \theta)$ for some $\Sigma, \theta$ as above. We say that $V$ is \emph{integer rectifiable} if it is rectifiable and the multiplicity takes integer values. It is known that $V$ is rectifiable if and only if at $\norm{V}$-a.e. $x \in \Omega$ there exists $\theta(x) >0$ and $T_x \in \Gr(n-1,n)$ such that 
\begin{equation} \label{eq: blow up of varifolds}
    (\Phi_{x,r})^{\#} V \weakto \theta(x) v(T_x) \qquad \text{weakly as varifolds. } 
\end{equation}
Here $\Phi_{x,r} (y) = (y-x)/r$ is the dilation map at $x$ and we define 
\begin{equation} \label{eq: image varifold}
    \langle (\Phi_{x,r})^{\#} V, \phi \rangle = r^{1-n} \int\phi(\Phi_{x,r} (y) , T) \, d V
\end{equation}
Given $V \in \mathbb{V}_{n-1}(\Omega)$ and $x \in \Omega$, the \emph{$(n-1)$-dimensional density} is defined by
\begin{equation}
    \Theta^{n-1}(V, x) : = \liminf_{r \to 0} \frac{\norm{V}(B_r(x))}{ \omega_{n-1} r^{n-1}}. 
\end{equation} 
We recall the following rectifiability criterion due to Allard.

\begin{theorem}[{\cite[Theorem~5.5]{All72}}] \label{P: Allard's rectifiability} 
Let $V \in \mathbb{V}_{n-1}(\Omega)$ and suppose that
$\delta V \in \mathcal{M}_{loc}(\Omega; \R^n)$ and
$\Theta^{n-1}(V,x) > 0$ for $\norm{V}$-a.e. $x \in \Omega$.
Then $V$ is rectifiable, that is, $V = v(\Sigma, \theta)$,
where $\Sigma$ is countably $(n-1)$-rectifiable and
$\theta = \Theta^{n-1}(V, \cdot) \in
L^1_{loc}(\mathcal{H}^{n-1} \llcorner \Sigma)$.
\end{theorem}

\paragraph{Diffuse varifolds. }Let $(u,f) \in H^2_{loc}(\Omega) \times L^2_{loc}(\Omega)$ be a solution to \eqref{eq:allen-cahn}. We denote by
    \begin{equation}
        \label{eq:energy-density-discrepancy}
        \mu_\eps  := \bigg( \frac{\eps }{2} \abs{\nabla u}^2 + \frac{W(u)}{\eps } \bigg) \, \Leb^n, \qquad
        \xi_\eps  := \bigg( \frac{\eps }{2} \abs{\nabla u}^2 - \frac{W(u)}{\eps } \bigg) \, \Leb^n,
        \qquad
        \alpha_{\eps} := \frac{f^2}{\eps} \, \Leb^n,
    \end{equation}
which are called \emph{energy density}, \emph{discrepancy}, and \emph{curvature} measure, respectively. With a slight abuse of notation, we use the same symbols to denote their densities with respect to the Lebesgue measure. The \emph{diffuse varifold} associated with $u$ is defined by
\begin{equation} \label{eq:diffuse-varifold}
    \langle V_\eps, \phi \rangle : =  \int_{\Omega} \phi(x, \nabla u (x)^\perp)\, \eps \abs{\nabla u}^2 \, dx,  
\end{equation}
where $\nabla u(x)^\perp$ is the orthogonal projection onto $\text{Span} (\nabla u(x))^\perp$. The latter is well defined whenever $\nabla u(x) \neq 0$. The mass of the diffuse varifold satisfies 
$$\norm{V_\eps} =  \eps \abs{\nabla u}^2 \mathcal{L}^n =  \mu_\eps + \xi_\eps. $$
When $u$ is smooth, the diffuse varifold $V_\eps$ can be seen as a superposition of $(n-1)$-rectifiable varifolds concentrated on the level sets of $u$. Indeed, by Sard's theorem, a.e. $t$ is a regular value and the critical set is $\norm{V_\eps}$-negligible. For any regular value, the level set $\Sigma_t = u^{-1}(\{t\})$ is a smooth embedded $(n-1)$-submanifold and $T_{x} (\{ \Sigma_t \} ) = \text{Span}(\nabla u(x))^\perp$. Therefore, by the Coarea formula we have 
\begin{equation}
    \langle V_\eps , \phi \rangle =  \int_{\R} \int_{\Sigma_t} \phi(x, T_x \Sigma_t) \eps \abs{\nabla u(x)} \, d \mathcal{H}^{n-1}(x) \, dt = \int_{\R} \langle v(\Sigma_t, \eps \abs{\nabla u}) , \phi \rangle \, dt. 
\end{equation}
For a smooth solution $(u,f)$ of \eqref{eq:allen-cahn}, we recall that the energy stress tensor is defined by 
    \begin{equation}
        T_\eps : = \mu_{\eps} \text{Id} - \eps \nabla u_{\eps} \otimes \nabla u_{\eps}. 
    \end{equation}
Straightforward manipulations on \eqref{eq:allen-cahn} show that 
    \begin{equation} \label{eq: energy stress equation}
        \div T_\eps = f \nabla u. 
    \end{equation}

\begin{lemma} \label{L: first variation of diffuse varifold}
Let $u,f$ be a smooth solution to \eqref{eq:allen-cahn} and let $V_\eps$ be the diffuse varifold associated with $u$ as in \eqref{eq:diffuse-varifold}. For any vector field $X \in C^\infty_c(\Omega; \R^n)$, the first variation formula \eqref{eq: first variation formula diffuse} holds. 
\end{lemma}

\begin{proof}
The proof relies on a standard computation. We include it for the reader's convenience. Denote by $\nu = \nabla u / \abs{\nabla u} $, whenever $\nabla u(x) \neq 0$. Let $X \in C^1_c(\Omega; \R^{n})$ be a test field. Using \eqref{eq: formula first variation}, \eqref{eq: formula orthogonal projection} and integrating by parts, we have 
\begin{align}
    \delta V_\eps (X) & = \int_{\Gr_{n-1} (\Omega)} \div_T (X) \, d V_\eps =  \int_{\Omega} \nabla X : (\textrm{Id} - \nu \otimes \nu) \eps \abs{\nabla u}^2 \, dx 
    \\ & = \int_{\Omega} \nabla X: (T_\eps + \xi_\eps \text{Id}) \, dx = \int_{\Omega} ( -\div (T_\eps) \cdot X + \xi_\eps \div(X) ) \, dx. 
\end{align}
Then, the conclusion follows by \eqref{eq: energy stress equation}. 
\end{proof} 

We also recall the approximate monotonicity formula for the diffuse varifolds. See \cite[Lemma 4.2]{RoSc06}. Let $(u_\eps,f_\eps)$ be a smooth solution to \eqref{eq:allen-cahn} in $\Omega$. For every $B_r(x) \Subset \Omega$, we define
        \begin{equation}
            \label{eq:density-eps}
                \Theta_{\eps}(r) := \frac{E_\eps(u_\eps, B_r(x))}{r^{n-1}}.
        \end{equation}
A direct computation shows that 
        \begin{equation}
            \label{eq:extended-monotonicity}
                \Theta_{\eps}'(r) = \frac{\eps}{r^{n-1}} \int_{\partial B_r(x)} \abs{\partial_{\nu} u_\eps}^2 - \frac{1}{r^n} \int_{B_r(x)} \xi_{\eps} + \frac{1}{r^n} \int_{B_r(x)} f_\eps \langle \nabla u_\eps, y-x \rangle. 
        \end{equation}
This is based on \eqref{eq: energy stress equation} which, at $x=0$, gives 
\begin{equation}
    \div(T_\eps y) = y\cdot \div T_\eps + \text{Tr}(T_\eps)  = f_\eps \nabla u_\eps \cdot y + n \mu_\eps - \eps \abs{\nabla u_\eps}^2.   
\end{equation}
In particular, it holds
        \begin{equation}
            \label{eq:key-identity-1}
                \bigg|\int_{B_r(x)} f_\eps \langle \nabla u_\eps, y-x \rangle \bigg| \le r \sqrt{2 \mu_\eps(B_r(x)) \alpha_\eps(B_r(x))}.
        \end{equation}

\paragraph{Strong Constancy Lemma. }The Strong Constancy Lemma has been introduced by Allard in \cite{All86}. In this note, we will need the following PDE version. For the reader's convenience, we include a short proof which is already contained in \cite[Lemma 3.2]{DePDeRGh18}. The argument relies on the following simple lemma of real analysis. 

\begin{lemma}[{\cite[Lemma 3.3]{DePDeRGh18}}] \label{L: weak to strong}
Let $\{v_j \}, \{a_j\}, \{b_j\} \subset L^1(\R^n) $ with the following properties: 
\begin{enumerate}
    \item[$(i)$] $0 \leq v_j = a_j + b_j$; 
    \item[$(ii)$] $\{b_j\}$ is strongly precompact in $L^1_{loc}(\R^n)$; 
    \item[$(iii)$] $a_j \to 0$ in $L^{1, \infty}$ and $a_j \weakto 0$ in the sense of distributions.  
\end{enumerate}
Then, $\{v_j\}$ is strongly precompact in $L^1_{loc}(\R^n)$. 
\end{lemma}

\begin{lemma} [Strong Constancy] \label{L: SCL} 
Let $v_j: B_1 \to \R, f_j: B_1 \to \R^n, W_j: B_1 \to \R^{n\times n}$ be smooth functions with compact support in $B_1$ satisfying 
\begin{equation} \label{eq:delta div div}
    \Delta v_j = \div \div (W_j) + \div f_j \qquad \text{in } B_1.   
\end{equation}
Assume that the following properties hold: 
\begin{enumerate}
    \item[$(i)$] $v_j \geq 0$; 
    \item[$(ii)$] $W_j \to 0$ strongly in $L^1(B_1)$;
    \item[$(iii)$] $\{f_j\}$ is bounded in $L^1(B_1)$. 
\end{enumerate}
Then, $\{v_j\}$ is precompact in $L^1(B_1)$. 
\end{lemma}

\begin{proof}
Since the $v_j,f_j,W_j$ have compact support in $B_1$, we can assume that \eqref{eq:delta div div} holds in $\R^n$. Hence, we have 
\begin{equation}
    v_j = (\Delta)^{-1} \div \div W_j +(\Delta)^{-1} \div f_j = : a_j + b_j,  
\end{equation}
where the inverse Laplacian is the convolution with the fundamental solution $E$ given by 
\begin{equation}
    E(x) = \begin{cases}
        c_n \abs{x}^{2-n} & n \geq 3, 
        \\ c_2 \log(\abs{x}) & n =2.  
    \end{cases}
\end{equation}
We show that $v_j, a_j, b_j$ satisfy the assumptions of \Cref{L: weak to strong}. We have 
\begin{equation}
    b_j = E * \div f_j = \sum_{i=1}^n  \partial_i E * f_j^i = \sum_{i=1}^n G^i * f^i_j, \qquad \text{where } G^i := \partial_i E. 
\end{equation}
The function $G^i$ is $L^1_{loc} (\R^n)$ and we recall that the operator $f \mapsto G^i * f$ is compact from $L^1_c(B_1)$ to $L^1_{loc}(\R^n)$ (see \cite[Corollary 4.28]{Brez11}). Since $\{f_j\}$ is bounded in $L^1_c(B_1)$, we infer that $\{b_j\}$ is precompact in $L^1_{loc}(\R^n)$. We consider the sequence $\{a_j\}$. We recall that $\Delta^{-1} \div \div$ is a Calder\'on-Zygmund operator (see \cite[Chapter 4]{Graf14}) and, in particular, it is bounded between $L^1$ and $L^{1, \infty}$. Since $W_j \to 0$ in $L^1(\R^n)$, we infer that $a_j \to 0$ in $L^{1, \infty}$ and $a_j \weakto 0$ in the sense of distributions. 
\end{proof}

\paragraph{Approximation. }The following result concerns the approximation of $H^2$ solutions to \eqref{eq:allen-cahn} with smooth solutions. 

\begin{lemma} \label{lem:approximation}
Let $\Omega \subset \mathbb{R}^n$ be an open set, and let $\{\varepsilon_j\} \subset (0,+\infty)$ be an infinitesimal sequence. Suppose that $u_j \in H^2_{loc}(\Omega)$ and
\[
  \sup_j\left[E_{\varepsilon_j}(u_j,\Omega)+\frac{1}{\varepsilon_j}\int_\Omega f_j^2\,dx\right]<+\infty, \qquad f_j:=-\eps_j \Delta u_j + \frac{W'(u_j)}{\eps_j}.
\]
Then there exist $\tilde{u}_j\in C^\infty(\Omega)$ such that
$\tilde{u}_j-u_j \to 0$ almost everywhere in $\Omega$ and, for every smooth bounded open set $U \Subset \Omega$,
\[
  \|\tilde{u}_j-u_j\|_{H^1(U)}
  +
  \|\tilde{\xi}_j-\xi_j\|_{L^1(U)}
  +
  \frac{\|\tilde{f}_j-f_j\|_{L^2(U)}}{\sqrt{\varepsilon_j}}\to 0,
\]
where $ -\tilde{f}_j:= -\varepsilon_j\Delta\tilde{u}_j
+ \varepsilon_j^{-1}W'(\tilde{u}_j)$, and $\xi_j$ and $\tilde{\xi}_j$
are the discrepancy measures associated with $u_j$ and $\tilde{u}_j$,
respectively. Moreover, letting $V_j, \tilde{V}_j$ be the diffuse varifolds as in \eqref{eq:diffuse-varifold} associated with $u_j, \tilde{u}_j$ respectively, if $V_j \weakto V$ as varifolds
in $\Omega$, then $\tilde{V}_j\weakto V$ as well.
\end{lemma}

\begin{proof}
To begin, we fix $j$. Since $\Delta u_j, f_j \in L^2_{loc}(\Omega)$, it follows that $W'(u_j)\in L^2_{loc}(\Omega)$ as well. As $W'$ is cubic,
this gives $u_j\in L^6_{loc}(\Omega)$. Let $\{\rho_\delta\}_{\delta>0}$ be a standard family of mollifiers and
set $u_{j,\delta}:=\rho_\delta*u_j$. On each $U\Subset\Omega$, the
convolution is defined for all sufficiently small $\delta$ and converges
to $u_j$ in both $H^2(U)$ and $L^6(U)$. In particular, we have
\[
  W'(u_{j,\delta})\to W'(u_j)\quad\text{in $L^2(U)$}, \qquad W(u_{j,\delta})\to W(u_j)\quad\text{in $L^1(U)$}.
\]
Therefore, as $\delta \to 0$ we have
\[
  \|f_{j,\delta}-f_j\|_{L^2(U)}+\|\xi_{j,\delta}-\xi_j\|_{L^1(U)}\to0,
\]
where $f_{j,\delta}:=\varepsilon_j\Delta u_{j,\delta}
-\varepsilon_j^{-1}W'(u_{j,\delta})$ and $\xi_{j,\delta}$ is the
discrepancy measure associated with $u_{j,\delta}$. We also have $V_{j,\delta}\rightharpoonup V_j$ in $U$, where
$V_{j,\delta}$ is the diffuse varifold associated with $u_{j,\delta}$
at scale $\varepsilon_j$ as in \eqref{eq:diffuse-varifold}. Indeed, since $\nabla u_{j,\delta}\to\nabla u_j$ in $L^2(U)$, replacing $|\nabla u_{j,\delta}|^2$ by $|\nabla u_j|^2$ in any varifold test integral introduces an error tending to zero. At almost every $x\in U$ where $\nabla u_j(x)\ne0$, we have
$\nabla u_{j,\delta}(x)\to\nabla u_j(x)$. Since $\|V_j\|$ is proportional
to $|\nabla u_j|^2\,dx$, the corresponding orthogonal planes converge at $\|V_j\|$-almost every $x\in U$.

To conclude, choose a countable dense family $(\varphi_k) \subset C_c( \Gr_{n-1}(\Omega))$
and an exhaustion $U_j\Subset\Omega$ such that $U_j$ contains the
projections of $\operatorname{supp}\varphi_1,\ldots,\operatorname{supp}\varphi_j$
onto the first factor. We may therefore choose $\delta_j$ such that 
\[
  \|u_{j,\delta_j} - u_j\|_{H^1(U_j)}
  +
  \|\xi_{j, \delta_j} - \xi_j\|_{L^1(U_j)}
  +
  \frac{\|f_{j,\delta_j}-f_j\|_{L^2(U_j)}}{\sqrt{\varepsilon_j}} \leq 2^{-j},
\]
\[
  |V_{j,\delta_j}(\varphi_k)-V_j(\varphi_k)|\le 2^{-j}
  \qquad\text{for }k=1,\ldots,j.
\]
Since $u_{j,\delta_j}$ is smooth in a neighborhood of $\overline{U}_j$,
its restriction to $U_j$ extends to a function $\tilde u_j\in C^\infty(\Omega)$.

Every $U\Subset\Omega$ is contained in $U_j$ for all sufficiently large
$j$, so the errors tend to zero on $U$. The uniform local mass bound in $\Omega$
and the density of the family of test functions give
$\tilde V_j-V_j \weakto 0$ as varifolds in $\Omega$. Finally, by our choice of $\delta_j$,
the series $\sum_j|\tilde u_j-u_j|^2$ is locally integrable in $\Omega$.
Hence $\tilde u_j-u_j\to0$ almost everywhere in $\Omega$.
\end{proof}

\section{Discrepancy and rectifiability of the limit} \label{s:discr and rect}

The aim of this section is to show that, under the bounds of
\Cref{T: main RS compactness}, the discrepancy $\xi_\eps$ converges to zero in $L^1_{loc}$ and that every weak limit $\mu$ of the energy density measures $\mu_\eps$ has positive $(n-1)$-dimensional density at $\mu$-almost every point. This is the content of \Cref{prop:positive-density}. Then, the rectifiability of limit varifolds and the lower semicontinuity \eqref{eq:mean-curvature-bound} in the context of \Cref{T: main RS compactness} follow by combination of \Cref{prop:positive-density} and the first variation formula \eqref{eq: first variation formula diffuse} and Allard's criterion (see \Cref{P: Allard's rectifiability}). See \Cref{prop:rectifiability} for details. 

A key ingredient toward the proof of \Cref{prop:positive-density} is
\Cref{lem:quantitative-discrepancy}, where we establish a
quantitative refinement of Chen's estimate~\cite[Theorem~3.6]{Chen96}. We show that the $L^1$-norm of the positive part of the discrepancy
vanishes locally at rate $O(\eps)$. This estimate allows us to show
that every weak limit $\mu$ of the energy density measures $\mu_\eps$
has positive $(n-1)$-dimensional density at $\mu$-almost every point,
a property that will be used to establish the vanishing of
the negative part of the discrepancy.

The proof of \Cref{prop:positive-density} builds on a nontrivial combination of \Cref{cor:clearing-out}, \Cref{lem:quantitative-discrepancy} and \Cref{lemma:10-estimate}. We begin with some preliminary facts. 

\begin{lemma}
    \label{lem:dirichlet-comparison}
    Let $U\subset\mathbb{R}^n$ be a smooth bounded domain,
    let $a\in C^\infty(\mathbb{R})$, and let $u,v\in C^\infty(\overline{U})$
    have the same trace on $\partial U$. Set
    \[
        F:=-\Delta u+a(u),
        \qquad
        G:=-\Delta v+a(v).
    \]
    Then $z:=v-u$ satisfies
    \begin{equation}
        \label{eq:dirichlet-comparison}
        \int_U |\nabla z|^2\,dx
        +\int_U \bigl(a(v)-a(u)\bigr)z\,dx
        =\int_U (G-F)z\,dx.
    \end{equation}
    In particular, if $a$ is nondecreasing, we have
    \[
        \|\nabla z\|_{L^2(U)}^2
        \le \|G-F\|_{L^2(U)}\|z\|_{L^2(U)}.
    \]
\end{lemma}

\begin{proof}
    Subtracting the two equations and testing with $z$, which vanishes
    on $\partial U$, gives~\eqref{eq:dirichlet-comparison}.
    If $a$ is nondecreasing, then $(a(v)-a(u))z\ge0$, and the estimate
    follows by Cauchy--Schwarz.
\end{proof}

Suppose now that $u$ satisfies $-\Delta u+W'(u)=f$ in $U$.
To apply Lemma~\ref{lem:dirichlet-comparison}, we write
\[
    -\Delta u+a(u)=F,
    \qquad
    F:=f+a(u)-W'(u).
\]
Having in mind the $L^2$ bound on $f$, it is natural to compare $u$ with $v$ solving $- \Delta v + a(v) = G$  where $G$ satisfies $F-G=f$. This forces $G=a(u)-W'(u)$ and leaves
us free to choose $a$. The function $v$ then satisfies
\begin{equation}
    \label{eq:comparison-residual}
    -\Delta v+W'(v)
    =(a-W')(u)-(a-W')(v).
\end{equation}
For nondecreasing $a$, Lemma~\ref{lem:dirichlet-comparison} and
Poincaré's inequality give an a priori $H^1$ bound on $v-u$.
We would like to use this bound to control the right-hand side
of~\eqref{eq:comparison-residual}. The simplest choice is to take
$a-W'$ linear. Setting $a(s):=W'(s)+\lambda s$ makes the right-hand
side equal to $\lambda(u-v)$.

For the quartic potential $W(s)=\tfrac14(1-s^2)^2$, we have
$a'(s)=3s^2+\lambda-1$. Thus $a$ is nondecreasing precisely when
$\lambda\ge1$, or equivalently, $W$ is $\lambda$-convex precisely
for these values of $\lambda$. We fix $\lambda=2$, which gives
the convenient lower bound $a'\ge1$.

\begin{corollary}
    \label{cor:penalized-dirichlet-comparison}
    Let $U\subset\mathbb{R}^n$ be a smooth bounded domain.
    Let $u\in C^\infty(\overline{U})$, and define $f:=-\Delta u+W'(u)$.
    Then there exists a unique $v\in C^\infty(\overline{U})$ with the
    same trace as $u$ such that
    \[
        -\Delta v+W'(v)+2v=2u
        \qquad\text{in }U.
    \]
    Moreover, $z:=v-u$ satisfies
    \begin{equation}
        \label{eq:penalized-comparison-estimate}
        \|\nabla z\|_{L^2(U)}^2
        +\frac12\int_U (1+u^2+v^2)z^2\,dx
        \le \frac12\|f\|_{L^2(U)}^2.
    \end{equation}
\end{corollary}

\begin{proof}
    As above, set $a(s):=W'(s)+2s$.
    By the direct method in the calculus of variations, the functional
    \[
        E_1(\varphi,U)+\int_U (\varphi-u)^2\,dx
        =\int_U \left(
            \frac12|\nabla\varphi|^2
            +W(\varphi)+\varphi^2-2u\varphi+u^2
        \right)\,dx
    \]
    admits a minimizer $v$ with trace $u$.
    Since $W$ is strictly $2$-convex, the functional is strictly convex,
    and $v$ is the unique solution of the corresponding Euler--Lagrange equation
    $-\Delta v+a(v)=2u$ with trace $v= u$ on $\partial U$. A truncation argument gives
    $v\in L^\infty(U)$, and elliptic regularity up to the (smooth)
    boundary yields $v\in C^\infty(\overline{U})$.

    Set $h :=  \int_0^1 W''(u+tz)\,dt$. Applying~\eqref{eq:dirichlet-comparison} with $F=f+2u$ and $G=2u$
    gives
    \[
        \int_U |\nabla z|^2\,dx+\int_U (2+h)z^2\,dx
        =-\int_U fz\,dx.
    \]
    Using $2|fz|\le f^2+z^2$, we obtain
    \[
        \int_U |\nabla z|^2\,dx
        +\int_U \bigg(\frac32+h\bigg)z^2\,dx
        \le \frac12\int_U f^2\,dx.
    \]
    For the quartic potential, $1+h=u^2+uv+v^2$. Hence
    \[
        \frac32+h
        =\frac12\bigl(1+u^2+v^2+(u+v)^2\bigr)
        \ge \frac12(1+u^2+v^2),
    \]
    which proves~\eqref{eq:penalized-comparison-estimate}.
\end{proof}

\begin{corollary}
    \label{cor:clearing-out}
    Let $n\ge2$. There exist constants $c_n,\Lambda_1>0$, depending
    only on $n$, such that the following holds for every
    $\delta\in(0,1/4)$. Let $v\in C^\infty(\overline{B_2})$, and set
    $g:=-\Delta v+W'(v)$. If
    \[
        E_1(v,B_2)\le c_n\delta^2,
    \]
    then
    \begin{equation}
        \label{eq:clearing-out-estimate}
        \int_{B_1\cap\{|v|\le1-\delta\}}
        \left(\frac12|\nabla v|^2+W(v)\right)\,dx
        \le \Lambda_1\|g\|_{L^2(B_2)}^2.
    \end{equation}
\end{corollary}

\begin{proof}
    Let $v_0$ minimize $E_1(\cdot,B_2)$ with boundary trace $v$. By truncation
    and elliptic regularity, we deduce $v_0\in C^\infty(\overline{B_2})$.
    It satisfies $\Delta v_0=W'(v_0)$ and
    $E_1(v_0,B_2)\le E_1(v,B_2)$. Set $z:=v-v_0$. Applying~\eqref{eq:dirichlet-comparison} on $B_2$
    with $a=W'$ and using $W''\ge-1$ gives
    \[ \int_{B_2}\bigl(|\nabla z|^2-z^2\bigr)\,dx
        \le \|g\|_{L^2(B_2)}\|z\|_{L^2(B_2)}.
    \]
    Since $\lambda_1(B_2)\ge\lambda_1((-2,2)^n)=n\pi^2/16>1$,
    Poincaré's inequality yields
    \begin{equation}
        \label{eq:clearing-out-comparison}
        \|\nabla z\|_{L^2(B_2)}+\|z\|_{L^2(B_2)}
        \le C_n\|g\|_{L^2(B_2)}.
    \end{equation}
Differentiating the equation for $v_0$ in a unit direction $e$
    and applying Kato's inequality, we find
    \[
        -\Delta|\partial_e v_0|
        \le -W''(v_0)|\partial_e v_0|
        \le |\partial_e v_0|.
    \]
    The interior estimate for subsolutions bounds
    $\|\partial_e v_0\|_{L^\infty(B_1)} \leq C_n\|\partial_e v_0\|_{L^2(B_2)}$ (see e.g.~\cite[Theorem~8.17]{Gilbarg-Trudinger}). Since $e$ is arbitrary, we have
    \begin{equation}
        \label{eq:clearing-out-gradient}
        \|\nabla v_0\|_{L^\infty(B_1)}
        \le C_n E_1(v_0,B_2)^{1/2}.
    \end{equation}
    Choose $c_n$ sufficiently small that~\eqref{eq:clearing-out-gradient}
    gives $\|\nabla v_0\|_{L^\infty(B_1)}\le\delta/8$. We claim that
    \begin{equation}
        \label{eq:clearing-out-wells}
        \bigl||v_0(x)|-1\bigr|\le\frac{\delta}{2}
        \qquad\text{for every }x\in B_1.
    \end{equation}
    Indeed, if~\eqref{eq:clearing-out-wells} fails at some point
    of $B_1$, since the oscillation of $v_0$ on $B_1$ is at
    most $\delta/4$, we would have $\bigl||v_0|-1\bigr|>\delta/4$
    throughout $B_1$. As $W(s)\ge\tfrac14\bigl||s|-1\bigr|^2$,
    this would give
    \[
        E_1(v_0,B_2)\ge\int_{B_1}W(v_0)\,dx
        \ge \frac{\omega_n}{64}\,\delta^2,
    \]
    contradicting $E_1(v_0,B_2)\le c_n\delta^2$ for $c_n< \omega_n/64$. This fixes the value of $c_n$. 

    Set $A_\delta:=B_1\cap\{|v|\le1-\delta\}$.
    By~\eqref{eq:clearing-out-wells}, $|z|\ge\delta/2$ on $A_\delta$,
    and hence
    \[
        \Leb^n(A_\delta)\le\frac{4}{\delta^2}\|z\|_{L^2(B_2)}^2.
    \]
    Moreover, on $A_\delta$ we have $1-|v|\le\delta/2+|z|\le2|z|$,
    so $W(v)\le4z^2$. Therefore,
    \begin{align*}
        \int_{A_\delta}
        \left(\frac12|\nabla v|^2+W(v)\right)\,dx
        &\le \|\nabla z\|_{L^2(B_2)}^2
        +\|\nabla v_0\|_{L^\infty(B_1)}^2\, \Leb^n(A_\delta) +4\|z\|_{L^2(B_2)}^2\\
        &\le \Lambda_1\|g\|_{L^2(B_2)}^2,
    \end{align*}
    where the last inequality follows from
    $\|\nabla v_0\|_{L^\infty(B_1)}\le\delta/8$, the bound on
    $\Leb^n(A_\delta)$, and~\eqref{eq:clearing-out-comparison}.
\end{proof}

We now prove a quantitative interior version of Chen's estimate for the
positive part of the discrepancy
\cite[Lemma~4.3 and Theorem~3.6]{Chen96}. It is convenient to introduce the quantity $b(s):=(1-s^2)/2$, so that $W= b^2$. We also set
\begin{equation}
    q(u):=\frac{|\nabla u|}{\sqrt{2}}-b(u).
\end{equation}
The analysis of a similar quantity 
$q_*(u):=|\nabla u|/\sqrt{2}-\sqrt{W(u)}$ appears in the equipartition
argument of Hutchinson and Tonegawa~\cite[Proposition~4.3]{HutTon}, as well as in the relative entropy estimate of Fischer, Laux and
Simon~\cite[Lemma~4]{FLS20}. In~\cite[Proposition~5.1]{PS21}, Pigati and Stern use an analogous
signed difference involving the covariant gradient in the abelian Higgs
model.

The quantities $q_*(u)$ and $\xi:=|\nabla u|^2/2-W(u)$ have the same
sign and vanish at the same points. Both vanish identically on
one-dimensional heteroclinic profiles. Since $\sqrt{W}=|b|\ge b$, we have
\begin{equation}
    \label{eq:discrepancy-factorization}
    \xi
    =q_*(u)\left(\frac{|\nabla u|}{\sqrt{2}}+\sqrt{W(u)}\right)
    \le q(u)\left(\frac{|\nabla u|}{\sqrt{2}}+\sqrt{W(u)}\right).
\end{equation}
Thus an $L^2$ bound on $q(u)_+$ yields an $L^1$ bound on $\xi_+$.
The advantage of taking $b$ instead of $|b|=\sqrt{W}$ is that $b(u)$
remains smooth across the wells. In the points where $u=\pm1$ and $\nabla u\ne0$,
the normal derivative of $|b(u)|$ jumps across the level set, giving
a positive measure contribution in $-\Delta q_*$ even when $\Delta u=W'(u)$.

\begin{lemma}
    \label{lem:quantitative-discrepancy}
    Let $U\subset\mathbb{R}^n$ be a smooth bounded domain,
    let $K\Subset U$, and set $d:=\mathrm{dist}(K,\partial U)$.
    For every $\eps>0$ and every $u \in C^\infty(\overline{U})$,
    set
    \[
        f:=-\eps\Delta u+\frac{W'(u)}{\eps},
        \qquad
        q:=\sqrt{\frac{\eps}{2}}\,|\nabla u|
        -\frac{b(u)}{\sqrt{\eps}}.
    \]
    Then, up to a universal constant, it holds
    \begin{equation}
        \label{eq:quantitative-q}
        \|q_+\|_{L^2(K)}
        \lesssim
        \sqrt{\eps}\,\|f\|_{L^2(U)}
        +\frac{\eps}{d}\,E_\eps(u,U)^{1/2}.
    \end{equation}
    In particular, we have
    \begin{equation}
    \label{eq:quantitative-discrepancy}
        \int_K \xi_+\,dx
        \lesssim
        \eps E_\eps(u,U)^{1/2}
        \bigg(
            \frac{\|f\|_{L^2(U)}}{\sqrt{\eps}}
            +\frac{E_\eps(u,U)^{1/2}}{d}
        \bigg).
    \end{equation}
    
\end{lemma}

\begin{proof}
    We first prove the estimates for $\eps =1 $ and then conclude by a scaling argument.     Let $u\in C^\infty(\overline{U})$, set $f:=-\Delta u+W'(u)$,
    and let $v$ be the function given by
    Corollary~\ref{cor:penalized-dirichlet-comparison}.
    Setting $z:=v-u$, we have
    \[
        \Delta v=W'(v)+2z.
    \]
    By~\eqref{eq:penalized-comparison-estimate}, we have
    \begin{equation}
        \label{eq:quantitative-z}
        \|\nabla z\|_{L^2(U)}^2
        +\frac12\int_U(1+u^2+v^2)z^2\,dx
        \le \frac12\|f\|_{L^2(U)}^2.
    \end{equation}
    Moreover, the minimality of $v$ gives $E_1(v,U)\le E_1(u,U)$.

    We first estimate the positive part of $q(v)$. Differentiating the equation for $v$
    and applying Kato's inequality to $\nabla v$ gives
    \[
        \Delta|\nabla v|
        \ge W''(v)|\nabla v|-2|\nabla z|
    \]
    in the sense of distributions. Moreover, since $b'(v)=-v$
    and $b''=-1$,
    \[
        -\Delta b(v)=|\nabla v|^2+v\bigl(W'(v)+2z\bigr).
    \]
    Combining these relations and using $W'(v)=v^3-v$, we obtain
    \begin{align}
        \notag
            \Delta q(v)
            &\ge \frac{W''(v)}{\sqrt{2}}|\nabla v|
            +|\nabla v|^2+vW'(v)+2vz-\sqrt{2}|\nabla z|\\[0.5ex] \label{eq:quantitative-kato}
            &=\bigl(1+v^2+2q(v)\bigr)q(v)
            +2vz-\sqrt{2}|\nabla z|.
    \end{align}

    On $\{q(v)>0\}$, the coefficient of $q(v)$
    in~\eqref{eq:quantitative-kato} is at least $1+v^2$.
    Choose $\zeta\in C_c^\infty(U;[0,1])$ with $\zeta=1$ on $K$
    and $|\nabla\zeta|\le 2/d$. Testing~\eqref{eq:quantitative-kato}
    with $\zeta^2q(v)_+$ and using
    \[
        2|vz|q(v)_+\le v^2q(v)_+^2+z^2,
        \qquad
        \sqrt{2}|\nabla z|q(v)_+
        \le \frac{1}{2} q(v)_+^2+|\nabla z|^2,
    \]
    we obtain
    \begin{equation}
        \label{eq:quantitative-cutoff}
        \frac12\int_U\zeta^2q(v)_+^2\,dx
        \le \int_U\zeta^2\bigl(|\nabla z|^2+z^2\bigr)\,dx
        +\int_U|\nabla\zeta|^2q(v)_+^2\,dx,
    \end{equation}
    where we used that
    $\nabla q(v)\cdot\nabla(\zeta^2q(v)_+)
    =|\nabla(\zeta q(v)_+)|^2-|\nabla\zeta|^2q(v)_+^2$
    almost everywhere in $U$.

    The first term on the right-hand side
    of~\eqref{eq:quantitative-cutoff} is bounded by
    $\|f\|_{L^2(U)}^2$ by~\eqref{eq:quantitative-z}.
    For the second term, since $b^2=W$, we have
    \[
        q(v)_+^2
        \le \left(\frac{|\nabla v|}{\sqrt{2}}+|b(v)|\right)^2
        \le 2\left(\frac{|\nabla v|^2}{2}+W(v)\right).
    \]
    Using $|\nabla\zeta|\le 2/d$ and $E_1(v,U)\le E_1(u,U)$,
    we conclude that
    \begin{equation}
        \label{eq:quantitative-q-comparison}
        \|q(v)_+\|_{L^2(K)}
        \le \sqrt{2}\,\|f\|_{L^2(U)}
        +\frac{4}{d}\,E_1(u,U)^{1/2}.
    \end{equation}
    It remains to compare $q(u)$ with $q(v)$. Since
    $2|b(u)-b(v)|=|u+v||z|$, we have
    \[
        |q(u)-q(v)|^2
        \le \left(
            \frac{|\nabla z|}{\sqrt{2}}+\frac12|u+v|\,|z|
        \right)^2
        \le |\nabla z|^2+(u^2+v^2)z^2.
    \]
    Hence~\eqref{eq:quantitative-z} gives
    $\|q(u)-q(v)\|_{L^2(U)}\le\|f\|_{L^2(U)}$.
    Combining this with~\eqref{eq:quantitative-q-comparison} yields
    \begin{equation}
        \label{eq:quantitative-q-unit}
        \|q(u)_+\|_{L^2(K)}
        \le (1+\sqrt{2})\|f\|_{L^2(U)}
        +\frac{4}{d}\,E_1(u,U)^{1/2}.
    \end{equation}
    It follows that
    \begin{align}
        \notag
            \int_K \xi_+\,dx
            &\le \sqrt{2E_1(u,K)}\,\|q(u)_+\|_{L^2(K)}\\ \label{eq:quantitative-discrepancy-unit}
            &\le \sqrt{2E_1(u,U)}
            \left(
                (1+\sqrt{2})\|f\|_{L^2(U)}
                +\frac{4}{d}\,E_1(u,U)^{1/2}
            \right),
        \end{align}
    where the first inequality follows
    from~\eqref{eq:discrepancy-factorization} and Cauchy-Schwarz.

    Finally, under the change of variables $x=\eps y$, the distance
    becomes $d/\eps$ and the forcing term becomes $\eps f_\eps(\eps y)$.
    For $w(y):=u_\eps(\eps y)$, we have
    $q(w)(y)=\sqrt{\eps}\,q_\eps(\eps y)$ and
    $\xi(w)(y)=\eps\,\xi_\eps(\eps y)$.
    Since $E_1(w,\eps^{-1}U)=\eps^{1-n}E_\eps(u_\eps,U)$,
    rescaling~\eqref{eq:quantitative-q-unit}
    and~\eqref{eq:quantitative-discrepancy-unit}
    gives~\eqref{eq:quantitative-q}
    and~\eqref{eq:quantitative-discrepancy}.
\end{proof}

The following lemma provides an estimate of the energy away from the phase transition. 

\begin{lemma}\label{lemma:10-estimate}

    Let $U\subset\mathbb{R}^n$ be a smooth bounded domain,
    let $K\Subset U$, and set $d:=\mathrm{dist}(K,\partial U)$.
    For every $\eps>0$ and every $u \in C^\infty(\overline{U})$,
    set
    \[
        f:=-\eps\Delta u+\frac{W'(u)}{\eps}.
    \]
    Then, for every $\delta\in(0,1/4)$, it holds
    \begin{equation}\label{eq:near-well-energy}
        \int_{K\cap\{|u|\ge1-\delta\}}
        \bigg(\frac{\eps}{2}\abs{\nabla u}^2+\frac{W(u)}{\eps}\bigg)\,dx
        \lesssim
        \bigg(\delta+\frac{\eps^2}{d^2}\bigg)E_\eps(u,U)
        +\eps\|f\|_{L^2(U)}^2,
    \end{equation}
    where the implicit constant is universal.
\end{lemma}

\begin{proof}
We first prove the estimates for $\eps =1 $ and then conclude by a scaling argument. The estimate~\eqref{eq:near-well-energy} follows by testing the equation
with a suitable function of $u$. The following argument shows how to
choose this function.

Suppose first that $u$ has compact support in $U$. Let
$g\colon\mathbb R\to\mathbb R$ be Lipschitz with $g(0)=0$, and set
$w:=-\Delta u+g(u)$. Testing with $g(u)$ gives
\begin{equation}\label{eq:convex1}
    \int_U g'(u)|\nabla u|^2\,dx+\int_U g(u)^2\,dx
    =\int_U w\,g(u)\,dx
    \le \frac12\int_U w^2\,dx+\frac12\int_U g(u)^2\,dx.
\end{equation}

If $g'\ge1$, the first term on the left-hand side controls the
Dirichlet energy of $u$. More generally, if $g'\ge1$ for $|s|>1-\delta$
and $g'\ge-\beta$ for $|s|<1-\delta$, splitting the Dirichlet energy
between the two regions gives
\begin{equation}\label{eq:convex2}
    \int_{\{|u|\ge1-\delta\}}|\nabla u|^2\,dx
    +\frac12\int_U g(u)^2\,dx
    \le
    \frac12\int_U w^2\,dx
    +\beta\int_{\{|u|<1-\delta\}}|\nabla u|^2\,dx.
\end{equation}
Here and below, the level sets $\{|u|=1-\delta\}$ do not contribute
to the Dirichlet energy, since $\nabla u=0$ almost everywhere on them.

Since $W$ is not convex, taking $g=W'$ does not provide the desired bound. Recall that  
$W''(0)=-1$, whereas~\eqref{eq:near-well-energy} requires $\beta$ to
be of order $\delta$. However, we can write the equation
$-\Delta u+W'(u)=f$ as $-\Delta u+g(u)=w$ by taking
$w:=f+g(u)-W'(u)$. Near each well, we want $g'=1$ to recover the Dirichlet energy and
$W'g\ge W$ to control the potential energy. If we also require $g$ to be affine on each connected component of
$\{|s|\ge 1-\delta\}$, then $g$ is uniquely determined there.
Extending $g$ to the remaining interval, we set
\[
    g_\delta(s):=
    \begin{cases}
        s+1, & s\le -1+\delta,\\[0.5ex]
        -\dfrac{\delta}{1-\delta}\,s, & |s|<1-\delta,\\[0.5ex]
        s-1, & s\ge 1-\delta.
    \end{cases}
\]
Substituting $w=f+g_\delta(u)-W'(u)$ in~\eqref{eq:convex1}, the terms involving $g_\delta(u)^2$ cancel.
For every $\delta\in(0,1/4)$, we have $g_\delta^2\le W'g_\delta$
on $\mathbb R$ and $W \le W'g_\delta$ on $\{|s|\ge1-\delta\}$.
Using the first of these two inequalities and applying Young's
inequality to $f g_\delta(u)$, we obtain
\begin{equation}\label{eq:convex3}
    \int_U g_\delta'(u)|\nabla u|^2\,dx
    +\frac12\int_U W'(u)g_\delta(u)\,dx
    \le \frac12\int_U f^2\,dx.
\end{equation}
Since $g_\delta'=-\delta/(1-\delta)$ on $\abs{s} < 1-\delta$, splitting
the Dirichlet energy as in~\eqref{eq:convex2} and using $W \le W'g_\delta$ on $\{|u|\ge 1-\delta\}$ gives
\[
    \int_{\{|u|\ge1-\delta\}}
    \left(\frac{|\nabla u|^2}{2}+W(u)\right)\,dx
    \lesssim \delta E_1(u,U)+\int_U f^2\,dx.
\]
For a general $u$ the argument is very similar. Choose $\zeta\in C_c^\infty(U;[0,1])$
equal to $1$ on $K$, with $|\nabla\zeta|\le 2/d$ and test the equation with $\zeta^2 g_\delta(u)$. This gives the same inequality
as~\eqref{eq:convex3}, with weight $\zeta^2$ and an additional term
on the left-hand side given by $\int 
2\zeta g_\delta(u)\,\nabla u\cdot\nabla\zeta$ coming from differentiating $\zeta$. By Young's inequality and $g_\delta^2\le W'g_\delta$, we get
\[
    2\bigg|
        \int_U \zeta g_\delta(u)\,\nabla u\cdot\nabla\zeta\,dx
    \bigg|
    \le
    \frac14\int_U \zeta^2 W'(u)g_\delta(u)\,dx
    +4\int_U |\nabla\zeta|^2|\nabla u|^2\,dx.
\]
In summary, we obtain
\begin{equation} \label{eq: transition energy 1}
    \int_U \zeta^2
    \left(g_\delta'(u)|\nabla u|^2
          +\frac14 W'(u)g_\delta(u)\right)\,dx
    \le \frac12\int_U \zeta^2 f^2\,dx
       +4\int_U |\nabla\zeta|^2|\nabla u|^2\,dx.
\end{equation}
The second term is $O(d^{-2}E_1(u,U))$. Since $\zeta=1$ on $K$ and $W \leq W' g_\delta$ on $\abs{s} \geq 1- \delta$, the left hand side of \eqref{eq: transition energy 1} we infer 
\begin{equation}
    \int_{K\cap\{|u|\ge1-\delta\}}
    \left(\frac{|\nabla u|^2}{2}+W(u)\right)\,dx
    \lesssim
    \left(\delta+\frac{1}{d^2}\right)E_1(u,U)+\int_U f^2\,dx.
\end{equation}
Finally, under the change of variables $x=\varepsilon y$, the distance
scales as $d/\varepsilon$ and the forcing becomes $\varepsilon f(\varepsilon y)$. Rescaling to the original variables, we obtain \eqref{eq:near-well-energy} as desired. 
\end{proof}

\subsection{Vanishing of the discrepancy: proof of Theorem~\ref{T:equipartition-intro}}

Here we state and prove the main result of this section. 

\begin{theorem}
    \label{prop:positive-density}
    Let $n\ge2$ and let $U\subset\mathbb{R}^n$ be a smooth bounded domain. For every $\eps>0$, let
    $u_\eps\in C^\infty(\overline{U})$ and set
    $f_\eps:=-\eps \Delta u_\eps+W'(u_\eps)/\eps$.
    Suppose that
    \[
        \limsup_{\eps\to0^+}
        \left(
            E_\eps(u_\eps,U)
            +\frac1\eps\int_U f_\eps^2\,dx
        \right)<+\infty.
    \]
    Let $\mu$ be any weak limit of the energy density measures
    $\mu_\eps$. Then
    \begin{equation}
        \label{eq:density-1}
        \lim_{r\to0^+}\frac{\mu(B_r(x))}{r^{n-1}}\in(0,\infty)
        \qquad\text{for $\mu$-almost every $x\in U$}.
    \end{equation}
\end{theorem}

\begin{proof}
    Along a subsequence for which $\mu_\eps\rightharpoonup\mu$,
    we may further assume that
    \[
        \alpha_\eps:=\frac1\eps f_\eps^2\,dx\rightharpoonup\alpha,
        \qquad
        \xi_\eps^-\,dx\rightharpoonup\nu
    \]
    for some nonnegative measures $\alpha,\nu$ on $U$.
    Fix $x\in U$ and write
    \[
        \Theta_\eps(r):=\frac{\mu_\eps(B_r(x))}{r^{n-1}},
        \qquad
        \Theta(r):=\frac{\mu(B_r(x))}{r^{n-1}}.
    \]
    Integrating~\eqref{eq:extended-monotonicity} on $[s,t]$ and
    using~\eqref{eq:key-identity-1}, we obtain
    \begin{equation}
        \label{eq:extended-monotonicity-2}
        \Theta_\eps(t)-\Theta_\eps(s)
        \ge
        -\int_s^t\frac{\xi_\eps(B_r(x))}{r^n}\,dr
        -\int_s^t
        \frac{\sqrt{2\mu_\eps(B_r(x))\alpha_\eps(B_r(x))}}
             {r^{n-1}}\,dr.
    \end{equation}
    By \Cref{lem:quantitative-discrepancy} we have  $\xi_\eps^+\to0$ in $L^1_{loc}(U)$. Thus,  passing
    to the limit gives
    \begin{equation}
        \label{eq:extended-monotonicity-3}
        \Theta(t)-\Theta(s)
        \ge
        \int_s^t\frac{\nu(B_r(x))}{r^n}\,dr
        -\int_s^t
        \frac{\sqrt{2\mu(B_r(x))\alpha(B_r(x))}}{r^{n-1}}\,dr.
    \end{equation}
    This holds first at every $t,s$ such that $\mu(\partial B_t(x)) + \mu(\partial B_s(x)) =0$ and then, by approximation
    from below, for every
    $0<s<t<\mathrm{dist}(x,\partial U)$.

    By the differentiation theorem of Radon measures (see \cite{Mag12}), for
    $\mu$-almost every $x\in U$ there exist $\Lambda_x\ge0$ and
    $0<r_x<\mathrm{dist}(x,\partial U)$ such that
    \begin{equation}
        \label{eq:diff-meas}
        \alpha(B_r(x))\le\Lambda_x\mu(B_r(x))
        \qquad\text{for every }0<r<r_x.
    \end{equation}
    At each such point, the nonnegativity of $\nu$
    and~\eqref{eq:extended-monotonicity-3} give
    \begin{equation}
        \label{eq:extended-monotonicity-4}
        \Theta'\ge-\sqrt{2\Lambda_x}\,\Theta
        \qquad\text{in }\mathcal{D}'((0,r_x)).
    \end{equation}
    Hence $r\mapsto e^{\sqrt{2\Lambda_x}r}\Theta(r)$ is
    nondecreasing on $(0,r_x)$, and
    \begin{equation}
        \label{eq:ex-lim-1}
        \lim_{r\to0^+}\Theta(r)
        =\inf_{0<r<r_x}e^{\sqrt{2\Lambda_x}r}\Theta(r)
        \in[0,\infty).
    \end{equation}

    It remains to rule out zero density. Suppose, by contradiction,
that there exists a compact set $F\Subset U$ of positive
$\mu$-measure on which the limit in~\eqref{eq:ex-lim-1} is zero.
We choose open sets $F\Subset V\Subset V'\Subset U$.

To derive a contradiction, we return
to~\eqref{eq:extended-monotonicity-2} before taking the limit $\eps \to 0$, in order to find finer estimates on the energy at scale $\eps$.
Indeed, combining Corollary~\ref{cor:clearing-out} with
Lemma~\ref{lemma:10-estimate}, we can show that, up to a set of
small $\mu_\eps$-measure, the density is bounded from below at
scale $2\eps$. The factor $2$ is chosen just for convenience.

More precisely, fix $0<\delta<\min\{
        1/4,\mathrm{dist}(V,\partial V')\}$ and let
\[
    S_\eps:=
    \bigl\{x\in V:\mu_\eps(B_{2\eps}(x))
    \ge c_n\delta^2\eps^{n-1}\bigr\},
\]
where $c_n$ is the constant appearing in Corollary~\ref{cor:clearing-out}. We choose a maximal $\eps$-separated family of points in
$V\setminus S_\eps$. The corresponding $\eps$-balls cover
$V\setminus S_\eps$ by maximality, while the disjointness of the
$\eps/2$-balls implies that every point belongs to at most $5^n$
of the $2\eps$-balls. At each such center, applying Corollary~\ref{cor:clearing-out}
at scale $\eps$ gives
\[
    \mu_\eps\bigl(
        B_\eps(x)\cap\{|u_\eps|\le1-\delta\}
    \bigr)
    \le\Lambda_1\eps^2\alpha_\eps(B_{2\eps}(x)).
\]
Summing these estimates and applying Lemma~\ref{lemma:10-estimate},
we obtain
\begin{align}
        \notag
        \mu_\eps(V\setminus S_\eps)
        &\le 5^n\Lambda_1\eps^2\alpha_\eps(V')
        +\mu_\eps\bigl(V\cap\{|u_\eps|\ge1-\delta\}\bigr)\\[0.5ex] \label{eq:positive-density-centres}
        &\le C(\delta+\eps^2).
\end{align}
We now use~\eqref{eq:extended-monotonicity-2} to propagate
the lower bound at scale $2\eps$ to every scale
$r\in[2\eps,\delta]$. Fix $x\in V$ and let $2\eps\le s<t\le\delta$.
Applying Young's inequality in~\eqref{eq:extended-monotonicity-2},
we obtain
\begin{align}
    \notag
    \Theta_\eps(t)-\Theta_\eps(s)
        &\ge
        -\int_s^t\frac{\mu_\eps(B_r(x))}{r^{n-1}}\,dr
        -\int_s^t\frac{\alpha_\eps(B_r(x))}{2r^{n-1}}\,dr
        -\int_s^t \frac{\xi_\eps^+(B_r(x))}{r^n} \,dr\\[1ex] \label{eq:Te-1}
        &\ge
        -\int_s^t\left(
            \Theta_\eps(r)
            +\frac1{2r^{n-1}}
            \left(
                \alpha_\eps(B_r(x))
                + \frac{\xi_\eps^+(B_r(x))}{\eps} 
            \right)
        \right)\,dr,
\end{align}
where in the last inequality we used that $\eps/r\le1/2$. The previous inequality suggests to introduce the measure
\[
    \beta_\eps:=
    \alpha_\eps+\frac{\xi_\eps^+}{\eps}.
\]
Notice that, by Lemma~\ref{lem:quantitative-discrepancy}, the measures $\beta_\eps$ have
uniformly bounded mass on $V'$. Fix now $x\in S_\eps$. Since $\mu_\eps(B_r(x))>0$ for every
$r\in[2\eps,\delta]$, from~\eqref{eq:Te-1} and arguing as in the derivation
of~\eqref{eq:extended-monotonicity-4}, we obtain
\[
    \Theta_\eps'(r)
    \ge
    -\left(
        1+\frac12
        \frac{\beta_\eps(B_r(x))}
             {\mu_\eps(B_r(x))}
    \right)\Theta_\eps(r)
    \qquad\text{in }\mathcal{D}'((2\eps,\delta)).
\]
Integrating this differential inequality and using that
$r-2\eps\le\delta$, we find 
\begin{align}
        \notag
        \Theta_\eps(r)
        &\ge
        \Theta_\eps(2\eps)e^{-\delta}
        \exp\left(
            -\frac12\int_{2\eps}^{\delta}
            \frac{\beta_\eps(B_s(x))}
                 {\mu_\eps(B_s(x))}\,ds
        \right)\\[1ex] \label{eq:positive-density-gronwall}
        &\ge
        2^{1-n}c_n\delta^2e^{-\delta}
        \exp\left(
            -\frac12\int_{2\eps}^{\delta}
            \frac{\beta_\eps(B_s(x))}
                 {\mu_\eps(B_s(x))}\,ds
        \right)
\end{align}
for every $2\eps\le r\le\delta$, where in the last inequality
we used the definition of $S_\eps$.

In view of~\eqref{eq:positive-density-gronwall}, we introduce
the quantity
\[
    J_\eps(x):=
    \int_{2\eps}^{\delta}
    \frac{\beta_\eps(B_s(x))}
         {\mu_\eps(B_s(x))}\,ds.
\]
A uniform upper bound on $J_\eps$ would give a uniform lower
bound on $\Theta_\eps$ in $[2\eps,\delta]$. For our purposes,
it suffices to establish such a bound on a set of sufficiently
large $\mu_\eps$-measure. We set
\[
    G_\eps:=\{x\in S_\eps:J_\eps(x)\le1\},
\]
where the upper bound $1$ is chosen just for convenience. By the definition of $J_\eps$, for every
$x\in S_\eps\setminus G_\eps$ there exists $s\in(2\eps,\delta)$
such that
\[
    \mu_\eps(B_s(x))<\delta\beta_\eps(B_s(x)).
\]
Applying Besicovitch covering theorem to this family of balls,
we obtain
\[
    \mu_\eps(S_\eps\setminus G_\eps)
    \le C_n\delta\beta_\eps(V')
    \le C\delta,
\]
where $C_n$ is the Besicovitch covering constant and
$C=C(V')$ is independent of $\eps$ and $\delta$.

Combining this estimate with~\eqref{eq:positive-density-centres}
and~\eqref{eq:positive-density-gronwall}, we conclude that
\begin{equation}
    \label{eq:positive-density-exception}
    \mu_\eps(V\setminus G_\eps)
    \le C_*(\delta+\eps^2)
\end{equation}
for some constant $C_*>0$ independent of $\delta$ and $\eps$, and
\begin{equation}
    \label{eq:positive-density-propagation}
    \mu_\eps(B_r(x))
    \ge 2^{1-n}c_n e^{-3/4}\delta^2r^{n-1}
    \qquad\text{for every $x\in G_\eps$ and $2\eps\le r\le\delta$}.
\end{equation}

We are now in a position to conclude the proof
of~\eqref{eq:density-1}. Recall that we are assuming,
by contradiction, the existence of a compact set $F\Subset U$
such that $\mu(F)>0$ and $\mu$ has zero density at every point
of $F$. We choose
\[
    0<\delta<
    \min\left\{
        \frac14,\,
        \mathrm{dist}(V,\partial V'),\,
        \frac{\mu(F)}{C_*}
    \right\}.
\]
By~\eqref{eq:positive-density-exception} and weak convergence,
every open neighborhood $W$ of $F$ contained in $V$ meets
$G_\eps$ for all sufficiently small $\eps$.
Otherwise, along a subsequence $\eps_j\to0$, we would have
\begin{align*}
         \mu(F)
        \le\mu(W)
        \le\liminf_{j\to+\infty}\mu_{\eps_j}(W)
        =\liminf_{j\to+\infty}
        \mu_{\eps_j}(W\setminus G_{\eps_j})
        \le\liminf_{j\to+\infty}
        \mu_{\eps_j}(V\setminus G_{\eps_j})
        \le C_*\delta,
\end{align*}
which contradicts the choice of $\delta$. Passing to a subsequence, we may choose
$x_\eps\in G_\eps$ converging to some $x\in F$. For every $0<r<\delta$ such that $\mu(\partial B_r(x))=0$,
passing to the limit in~\eqref{eq:positive-density-propagation}
gives
\[
    \mu(B_r(x))
    =\lim_{\eps\to0^+}\mu_\eps(B_r(x_\eps))
    \ge 2^{1-n}c_n e^{-3/4}\delta^2r^{n-1}.
\]
This contradicts the choice of $F$ and proves~\eqref{eq:density-1}.

\end{proof}


\begin{proof}[Proof of Theorem~\ref{T:equipartition-intro}]
     Since $\xi_\eps^-\le \mu_\eps$, we have $\nu\le\mu$.
    By~\eqref{eq:extended-monotonicity-3} and~\eqref{eq:diff-meas},
    for $\mu$-almost every $x$ and $0<t<r_x$,
    \[
        \int_0^t\frac{\nu(B_r(x))}{r^n}\,dr
        \le \Theta(t)+\sqrt{2\Lambda_x}\int_0^t\Theta(r)\,dr
        <+\infty.
    \]
    On the other hand, differentiation of measures gives
    \[
        \lim_{r\to0^+}\frac{\nu(B_r(x))}{r^{n-1}}
        =\frac{d\nu}{d\mu}(x)
         \lim_{r\to0^+}\frac{\mu(B_r(x))}{r^{n-1}}
        \qquad\text{for $\mu$-almost every $x$}.
    \]
    By~\eqref{eq:density-1}, wherever $d\nu/d\mu(x)>0$ the integrand
    above is bounded below by a positive multiple of $1/r$ for all
    sufficiently small $r$. Hence $\nu=0$. Since the same argument
    applies along every subsequence, $\xi_\eps^-\rightharpoonup0$
    along the full family. Together with the bound on
    $\xi_\eps^+$ given by Lemma~\ref{lem:quantitative-discrepancy}, this completes the proof.
\end{proof}

We conclude proving the rectifiability of the limit varifold and the lower semicontinuity inequality \eqref{eq:mean-curvature-bound} in the setting of \Cref{T: main RS compactness}. This follows by \Cref{prop:positive-density}, the first variation formula \eqref{eq: first variation formula diffuse} and Allard's rectifiability theorem, namely \Cref{P: Allard's rectifiability}.

\begin{corollary} \label{prop:rectifiability} 
Under the assumptions of \Cref{T: main RS compactness}, the limit varifold $V$ is $(n-1)$-rectifiable with curvature in $L^2$ and the lower semicontinuity \eqref{eq:mean-curvature-bound} holds. Moreover, $\mu_j \weakto \norm{V}$ weakly as measures and $\xi_j \to 0$ in $L^1_{loc}(\Omega)$. 
\end{corollary}

\begin{proof}
By \Cref{lem:approximation}, we can  assume that $u_j$ is smooth in $\Omega$. By \Cref{lem:quantitative-discrepancy}, the sequence $\{ u_j\}$ satisfies the assumptions of \Cref{prop:positive-density}. Thus, $\xi_j \to 0$ in $L^1_{ loc}$ and, letting $\mu$ any weak limit of the energy density measures $\{\mu_j\}$, then \eqref{eq:density-1} holds. To show that $\mu = \norm{V}$, we recall that 
$$ \norm{V_j} =  \eps_j \abs{\nabla u_j}^2 \mathcal{L}^n = \mu_j + \xi_j $$
and passing to the limit along the subsequence that realizes $\mu$. 

To show that $V$ is rectifiable, we invoke Allard's theorem (see \Cref{prop:rectifiability}). By \eqref{eq:density-1} and the fact that $\mu = \norm{V}$, we deduce that $\Theta^{n-1}(V, x) > 0$ at $\norm{V}$-a.e. $x\in \Omega$. We show that $\delta V$ is a measure and that the lower semicontinuity bound \eqref{eq:mean-curvature-bound} holds. 

To this end, by \eqref{eq:energy+variation bound} we can assume that $\alpha_j \weakto \alpha $ weakly. Using \Cref{L: first variation of diffuse varifold}, for any vector field $X \in C^1_c(\Omega; \R^n)$ we have 
\begin{align}
    \delta V(X) & = - \lim_{j \to \infty} \int f_j \nabla u_j \cdot X \, dx  
    \\ & \leq  \norm{X}_{C^0} \limsup_{j \to \infty} \sqrt{ \alpha_j(\spt(X)) \, \mu_j(\spt(X))} 
    \\ & \leq  \norm{X}_{C^0} \sqrt{\alpha(\spt(X)) \, \norm{V}(\spt(X))}.  
\end{align}
Thus, by Riesz representation theorem, we infer that $\delta V = H_V \norm{V}$ and for any $U \Subset \Omega$ we have 
\begin{equation}
    \int_U \abs{H_V}^2 \, d \norm{V} \leq \alpha(U) \leq \liminf_{j \to \infty} \alpha_j(U) \leq \liminf_{j \to \infty} \alpha_j(\Omega). 
\end{equation}
Finally, taking the supremum with respect open sets $U \Subset \Omega$, then \eqref{eq:mean-curvature-bound} follows immediately. In particular $H_V \in L^2(\norm{V}, \Omega)$. 
\end{proof} 

\section{Integrality of the limit} \label{s: integrality}

In this section, we focus on the integrality of the limit varifold produced by \Cref{prop:rectifiability}. This is based on the following result. We denote by $x = (z,t) \in \R^{n-1}\times \R$, $T = \R^{n-1} \times \{0\}$, $B_1^{n-1} = B_1 \cap T$. 

\begin{theorem} \label{T: integrality}
Let $\{\eps_j\} \subset (0, +\infty)$ be an infinitesimal sequence. Let $\{u_j\}$ be a smooth sequence of solutions to $-\eps_j \Delta u_j + \eps_j^{-1} W'(u_j) = f_j$ in $B_4$. Suppose that the following conditions are satisfied: 
\begin{enumerate}
    \item[$(i)$] \eqref{eq:energy+variation bound} holds in $B_4$; 
    \item[$(ii)$] letting $V_j$ be the diffuse varifolds associated to $u_j$ as in \eqref{eq:diffuse-varifold}, then $V_j \weakto V = \theta v(T)$ weakly as varifolds in $B_4$. 
\end{enumerate}
Then, $\theta \in \sigma \N$. 
\end{theorem}

The proof of \Cref{T: integrality} relies on the following heuristic argument, following the lines of \cite[Theorem 6.1]{PS21}. Fix a cut off $\chi \in C^\infty_c((-2,2); [0,1])$ with $\chi \equiv 1$ in $[-1,1]$ and, given $u_j$ as in \Cref{T: integrality}, define the energy density integrated in vertical slices as follows
\begin{equation} \label{eq: sliced energy density}
    g_j(z) : = \int_{-2}^2 \chi(t) \, \mu_j(z,t) \, dt \qquad z \in B_2^{n-1}. 
\end{equation}
Then, by the weak convergence $\norm{V_j} \weakto \theta \mathcal{H}^{n-1} \llcorner (T \cap B_4)$, we infer that $g_j \mathcal{H}^{n-1} \weakto \theta \mathcal{H}^{n-1}$ in duality with $C_c(B_2^{n-1})$. Therefore, we deduce that 
\begin{equation}
    \lim_{j \to \infty} \int_{B_1^{n-1}} g_j (z) \, dz  = \omega_{n-1} \theta. 
\end{equation}
To prove that $\theta$ is a multiple of $\sigma$, we use \Cref{L: SCL} to show that $g_j$ converges to $\theta$ strongly in $L^1(B_1^{n-1})$. Furthermore, almost every vertical slice $u_j(z, \cdot)$ solves a one-dimensional version of \eqref{eq:allen-cahn}, with a $L^2$ error that can be made small for a large portion of slices. For such \emph{good} slices, the associated energy turns out to be closed to a multiple of $\sigma$. This is proved counting the number of monotone transitions of the one dimensional profile where most of the energy is concentrated. Each monotone transition has energy comparable to that of the one dimensional optimal profile, provided that the discrepancy is small. More precisely, we will prove the following results, inspired by \cite[Proposition 6.6]{PS21}. In the setting of \Cref{T: integrality}, we denote by 
\begin{equation}
    M : = \sup_{j} E_{\eps_j}(u_j, B_4) + \int_{B_4} \frac{f_j^2}{\eps_j} \, dx. 
\end{equation}

\begin{proposition} \label{P: selection of good points}
There exists a universal constant $\eps_0$ depending only on $n,W, M$ with the following properties. Let $\{u_j\}$ be a sequence as in \Cref{T: integrality}. For any $\eps_j < \eps_0$ there exists a set $G_j \subset B_1^{n-1}$ such that 
\begin{equation}
    \Leb^{n-1} (G_j) \geq \frac{\omega_{n-1}}{2}, \qquad \lim_{j \to \infty} \sup_{z \in G_j} \dist( g_j(z) , \sigma \N) =0.  
\end{equation} 
\end{proposition}

We discuss the proof of \Cref{T: integrality} given \Cref{P: selection of good points} and \Cref{L: SCL}. The proof of \Cref{P: selection of good points} will be described in the following section. 

\begin{proof} [Proof of \Cref{T: integrality} given \Cref{P: selection of good points}] 
Recall that the energy stress tensor 
$$T_j  = \mu_{\eps_j} \text{Id} - \eps_j \nabla u_{\eps_j} \otimes \nabla u_{\eps_j} $$ 
satisfies \eqref{eq: energy stress equation}. Thus, given $Y \in C^1_c(B_2^{n-1}; \R^{n-1})$, we multiply \eqref{eq: energy stress equation} with the vector field $X(z,t) = \chi(t) Y(z) \in C^1_c(B_4; \R^n)$. Here and in the following, with a slight abuse of notation, we identify $Y \in \R^{n-1}$ with $(Y,0) \in \R^n$. Hence, integrating by parts, we have 
    \begin{align}
        - \int_{B_4} f_j \nabla u_j \cdot X \, dx & = \int_{B_4} (\chi' \, T_j : e_n \otimes Y + \chi T_j : \nabla Y ) \, dx
        \\ & = \int_{B_4} (\chi' \, T_j : e_n \otimes Y + \chi \mu_j \div(Y) - \eps_j \chi DY : \nabla u_j \otimes \nabla u_j ) \, dx. 
    \end{align}  
    Recalling the definition of $g_j$ and $T_j$, we have  
    \begin{align}
          L_j(D Y) & : = \int_{B_2^{n-1}}  g_j \div Y \, dz  
          \\ & = - \underbrace{\int_{B_4} \chi \, f_j \nabla_z u_j \cdot Y \, dx}_{= I_j(Y)} -  \underbrace{\eps_j \int_{B_4} \chi' \, (Y \cdot \nabla_z u_j) \partial_n u_j \, dx}_{=II_j(Y)} + \underbrace{\eps_j \int_{B_4} \chi \, DY: \nabla u_j \otimes \nabla u_j \, dx}_{= III_j(Y)},
\end{align}
where we used that 
$$T_j : e_n \otimes Y = \mu_j \, Y \cdot e_n - \eps_j (Y\cdot \nabla u_j ) (e_n \cdot \nabla u_j) = -\eps_j \partial_n u_j \, (Y \cdot \nabla_z u_j).$$
We claim that the operator $L_j$ defined by the integration of $g_j \div (Y)$ satisfies 
\begin{equation} \label{eq: operator norm decay}
    \abs{L_j(DY) }  \leq \omega(\eps_j) \norm{DY}_{L^\infty} \qquad \forall Y \in C^1_c(B_2^{n-1}),  
\end{equation}
where $\omega(\eps_j) \to 0$ as $j \to \infty$. We estimate separately $I_j, II_j, III_j$. In the following computations, the implicit constants depend only on $\chi, M$. We have 
\begin{align}
    \abs{I_j(Y)} \lesssim  \norm{Y}_{L^\infty} \norm{\eps_j^{- 1/2} f_j }_{L^2(B_4)} \underbrace{\norm{\eps_j^{1/2} \nabla_z u_j}_{L^2(B_2^{n-1} \times (-2,2))}}_{= \omega_1(\eps_j)} \lesssim \omega_1(\eps_j) \norm{D Y}_{L^\infty}. 
\end{align}
We observe that $\omega_1(\eps_j) \to 0$ by \eqref{eq: decay of tangential derivatives}. Similarly, we estimate $II_j(Y)$
\begin{equation}
    \abs{II_j (Y)} \lesssim  \norm{Y}_{L^\infty} \norm{\partial_n u_j}_{L^2(B_4)} \norm{\eps_j^{1/2} \nabla_z u_j }_{L^2(B_2^{n-1} \times (-2,2))} \lesssim  \omega_1(\eps_j) \norm{D Y}_{L^\infty}.
\end{equation}
To estimate $III_j(Y)$ we have 
\begin{equation}
    \abs{III_j (Y)} = \abs{\int_{B_4} \eps_j  \chi \sum_{i,j=1}^{n-1} \partial_i Y_j \,  \partial_i u_j \,  \partial_j u_j \, dx } \lesssim  \omega_1(\eps_j)^2 \norm{DY}_{L^\infty}.  
\end{equation}
Once \eqref{eq: operator norm decay} is proved, we conclude the proof as follows. By Hahn--Banach, the operator $L$ admits an extension $\Hat{L} : C_c(B_2^{n-1}; \R^{(n-1) \times (n-1)}) \to \R$ with the same operator norm. Hence, by Riesz representation theorem, we find $ R_j \in \mathcal{M}(B_2; \R^{(n-1) \times (n-1)})$ such that 
\begin{equation}
    \Hat{L}_j(Z) = \int_{B_2} Z \, d R_j \, \qquad \norm{R_j}_{\mathcal{M}(B_2^{n-1})} = \norm{\Hat{L}_j}_{(C_c(B_2^{n-1}))'} \leq \omega(\eps_j). 
\end{equation}
Taking $Y = \phi e_i$ where $\phi \in C^1_c(B_2^{n-1})$ and $i =1, \dots n-1$, we have 
\begin{equation}
    \int_{B_2^{n-1}} g_j \partial_i \phi \, dz = L_j (D Y) = \int_{B_2^{n-1}} \partial_\ell \phi  \, d (R_j)_\ell^i. 
\end{equation}
To summarize, we have shown
\begin{equation} \label{eq: gradient equation}
    \nabla g_j = \div (R_j) \qquad \text{in } \mathcal{D}'(B_2^{n-1}; \R^{n-1}). 
\end{equation}
We take a cut off $\eta \in C_c^\infty(B_2^{n-1}; [0,1])$ with $\eta \equiv 1$ in $B_1^{n-1}$ and a radial nonnegative mollifier $\rho \in C^\infty_c(B_1^{n-1})$ with $\int \rho \, dz =1$. Then, for any $j$ we find $\delta_j>0$ such that
\begin{equation} \label{eq: smallness of convolution}
    \norm{ \eta g_j - (\eta g_j) * \rho_{\delta_j}  }_{L^1(B_2^{n-1})} \leq \eps_j. 
\end{equation}
Then, we define $k_j : = (\eta g_j) * \rho_{\delta_j}$ and, using \eqref{eq: gradient equation}, we compute 
\begin{equation}
    \Delta k_j = \div \div \underbrace{((R_j \eta) * \rho_{\delta_j}) }_{ = S_j} + \div \underbrace{ ( (g_j \nabla \eta - R_j \nabla \eta) * \rho_{\delta_j})}_{= h_j}.  
\end{equation}
We observe that $k_j$ satisfies the assumptions of \Cref{L: SCL}:
\begin{enumerate}
    \item[$(i)$] $k_j, S_j, h_j \in C^\infty_c(B_2^{n-1})$ with $k_j \geq 0$; 
    \item[$(ii)$] $\norm{S_j}_{L^1(B_2^{n-1})} \leq \norm{R_j \eta}_{\mathcal{M}(B_2^{n-1})} \to 0$ as $j \to \infty$; 
    \item[$(iii)$] $ \norm{h_j}_{L^1(B_2^{n-1})} \leq \norm{(g_j \textrm{Id}  - R_j  ) \nabla \eta}_{\mathcal{M}(B_2^{n-1})}$ is uniformly with respect to $j$. 
\end{enumerate}
Then, the sequence $k_j$ is strongly precompact in $L^1(B_2^{n-1})$. Using  \eqref{eq: smallness of convolution} and the fact that $k_j \weakto \eta \theta$, we infer $g_j \eta \to \eta \theta$ strongly in $L^1(B_2^{n-1})$. In particular, $g_j \to \theta $ strongly in $L^1(B_1^{n-1})$. Moreover, testing the weak convergence with $\mathds{1}_{B_1^{n-1}}$ we have 
\begin{equation} \label{eq: conv of average}
    \lim_{j \to \infty} \fint_{B_1^{n-1}} g_j(z) \, dz = \theta. 
\end{equation}
Hence, we have 
\begin{equation} \label{eq: conv strong L1}
    g_j - \fint_{B_1^{n-1}} g_j(z) \, dz \to 0 \qquad \text{in } L^1(B_1^{n-1}). 
\end{equation}
To conclude that $\theta \in \sigma \N$, by \Cref{P: selection of good points} for any $j$ large enough we find a point $z_j \in G_j$ such that 
\begin{align} \label{eq: pointwise conv}
     \bigg| g_j(z_j) - \fint_{B_1^{n-1}} g_j(z) \, dz \bigg| & \leq \frac{1}{\mathcal{H}^{n-1}(G_j)} \bigg\| g_j - \fint_{B_1^{n-1}} g_j(z) \, dz \bigg\|_{L^1(G_j)} 
    \\ & \leq \frac{2}{\omega_{n-1}} \bigg\| g_j - \fint_{B_1^{n-1}} g_j(z) \, dz \bigg\|_{L^1(B_1^{n-1})}. 
\end{align}
Then, we recall that 
\begin{align}
    \dist(\theta, \sigma \N) & \leq \lim_{j \to \infty} \bigg| \theta - \fint_{B_1^{n-1}} g_j(z) \, dz \bigg| + \bigg| g_j(z_j) - \fint_{B_1^{n-1}} g_j(z) \, dz \bigg| + \dist(g_j (z_j), \sigma \N).  
\end{align}
The first term vanishes by \eqref{eq: conv of average}, the second one vanishes by \eqref{eq: conv strong L1} and \eqref{eq: pointwise conv}, the third one vanishes by the fact that $z_j \in G_j$ and \Cref{P: selection of good points}. 
\end{proof}

\subsection{Selection of good fibers}

This section aims to prove \Cref{P: selection of good points}. We begin with the following lemma, which is a direct consequence of varifolds convergence. 

\begin{lemma} \label{L: cons of varifold convergence}
Under the assumptions of \Cref{T: integrality}, we have
\begin{align} 
    \lim_{j \to \infty} \eps_j \int_K  \abs{\nabla u_j}^2 \, dx & = 0 \qquad \forall K \Subset B_4 \setminus T, \label{eq: decay away from limit plane}
    \\  \lim_{j \to \infty} \eps_j \int_{K} \abs{\nabla_z u_j}^2 \, dx & = 0 \qquad \forall K \Subset B_4, \label{eq: decay of tangential derivatives}
    \\ \lim_{j \to \infty} \eps_j^3 \int_{K} \abs{\Delta_z u_j}^2 \, dx & = 0 \qquad \forall K \Subset B_4.  
 \label{eq: decay of tangential laplacian} 
\end{align} 
\end{lemma}

\begin{proof}
Let $V_j$ be the diffuse varifold associated with $u_j$ as in \eqref{eq:diffuse-varifold}. Since $\norm{V_j} = \eps_j \abs{\nabla u_j}^2 \Leb^n \weakto  \theta \mathcal{H}^{n-1} \llcorner (T \cap B_4)$, \eqref{eq: decay away from limit plane} follows by the properties of weak convergence. To check \eqref{eq: decay of tangential derivatives}, fix a radius $\rho< 4$ and test the weak convergence with 
$$\Phi(x,S) = (1-(\nu_S \cdot e_n)^2) \mathds{1}_{B_\rho}(x), \qquad \text{where } S = (\text{Span}(\nu_S))^\perp. $$ 
Since $V = \theta \, v(T)$, we have 
\begin{align}
0 = \langle V, \Phi \rangle = \lim_{j \to \infty} \langle V_j, \Phi \rangle = \lim_{j \to \infty} \int_{B_\rho} \left( 1 - \frac{(\partial_n u_j)^2}{\abs{\nabla u_j}^2} \right) \eps_j \abs{\nabla u_j}^2 \, dx = \lim_{j \to \infty} \int_{B_\rho} \eps_j \abs{\nabla_z u_j}^2 \, dx.      
\end{align}
We prove \eqref{eq: decay of tangential laplacian}. Fix an index $i =1, \dots, n-1$ and $\eta \in C^\infty_c(B_4)$. Multiplying \eqref{eq:allen-cahn} by $\partial_{i} (\eta^2 \partial_i u_j) $, we have 
\begin{equation}
    \underbrace{\eps_j^2 \int \Delta u_j \, \partial_i(\eta^2 \partial_i u_j) \, dx}_{= I_j} = \underbrace{\int W'(u_j) \, \partial_i (\eta^2 \partial_i u_j) \, dx}_{= II_j} - \eps_j \int f_j \, 
    \partial_i (\eta^2 \partial_i u_j) \, dx. 
\end{equation}
Integrating by parts, we have 
\begin{align}
    I_j & = \eps_j^2 \int \abs{\nabla \partial_i u_j}^2 \eta^2 \, dx + \eps_j^2 \int 2 \eta \partial_i u_j \nabla \partial_i u_j \cdot \nabla \eta \, dx, 
    \\ II_j & = - \int W''(u_j) \eta^2 \abs{\partial_ i u_j}^2 \, dx \leq \int \eta^2 \abs{\partial_i u_j}^2 \, dx, 
\end{align}
since $W''\geq -1$. In summary, we have 
\begin{align}
    \eps_j^2 \int \eta^2 \abs{\nabla \partial_i u_j}^2 & \leq \int \eta^2 \abs{\partial_i u_j}^2 
    \\ & - \underbrace{\eps_j^2 \int 2 \eta \,  \partial_i u_j \, \nabla \eta \cdot \partial_i \nabla u_j}_{=A_j} - \underbrace{\eps_j \int f_j \eta^2 \partial_{ii} u_j}_{=B_j} - \underbrace{2 \eps_j \int f_j \, \eta \, \partial_i \eta \, \partial_i u_j}_{=C_j}. 
\end{align}
By Young's inequality, we estimate 
\begin{align}
    A_j &  \leq \frac{\eps_j^2}{4} \int \eta^2 \abs{\nabla \partial_i u_j}^2 + 4 \eps_j^2 \int \abs{\nabla \eta}^2 \abs{\partial_i u_j}^2, 
    \\ B_j & \leq \frac{\eps_j^2}{4} \int \eta^2 \abs{\partial_{ii} u_j}^2 +  \int \eta^2 f_j^2, 
    \\  C_j & \leq \eps_j \int \abs{\eta \, \partial_i \eta} \, f_j^2  + \eps_j \int \abs{\eta \, \partial_i \eta } \, \partial_i u_j^2.   
\end{align}
Thus, we have 
\begin{equation}
    \frac{\eps^2}{2} \int \eta^2 \abs{\nabla \partial_i u_\eps}^2 \lesssim \int_{\spt(\eta)}  \abs{\partial_i u_\eps}^2 +  \int_{\spt(\eta)} f_\eps^2,   
\end{equation}
where the implicit constant depends only on $\eta$. The conclusion follows multiplying by $\eps_j$ and using \eqref{eq:energy+variation bound}, \eqref{eq: decay of tangential derivatives}. 
\end{proof}

The proof of \Cref{P: selection of good points} relies on the following energy quantization lemma for one dimensional profiles. 

\begin{lemma} \label{L: one-d energy quantization} 
Let $K \geq 1$ be given. There exist  constants $\eta_0,C > 0$ depending only on $K, W$ with the following property. Let $v \in C^2((\alpha, \beta)) \cap C^1([\alpha, \beta])$ be a solution to 
\begin{equation}
    v'' - W'(v) = r \qquad \text{in } (\alpha, \beta).  
\end{equation}
Denote by 
\begin{equation}
    e_v : = \frac{\abs{v'}^2}{2} + W(v), \qquad H_v : = \frac{\abs{v'}^2}{2} - W(v) \qquad s \in [\alpha, \beta].  
\end{equation} 
Let $\eta \leq \eta_0$ and assume that 
\begin{align} \label{eq: assumption smallness 1D profile}
    \int_{\alpha}^\beta e_v(t) \, dt \leq K \, \quad \text{and} \quad   e_v(\alpha) + e_v(\beta) + \int_\alpha^\beta \abs{H_v(t)} \, dt + \sqrt{2K} \norm{r}_{L^2((\alpha, \beta))} \leq \eta. 
\end{align}
There exists $N \in \N$ such that 
\begin{equation}
    \abs{\int_\alpha^\beta e_v(t) \, dt - \sigma N} \leq C \eta.  
\end{equation} 
\end{lemma}

\begin{proof} 
Fix $K \geq 1$ and $0< \eta < \frac{1}{4}$. To begin, we observe that $H_v$ satisfies 
$$H_v' = (v'' - W'(v)) v' = r v'. $$
Thus, we estimate 
\begin{equation}
    \norm{H_v}_{L^\infty} \leq e_v(\alpha) + \norm{r}_{L^2} \norm{v'}_{L^2} \leq \eta. 
\end{equation} 
By the properties of the potential, we find a constant $c_1>0$ such that 
\begin{equation} \label{eq: quadratic lower bound potential}
    2 c_1 (1+s)^2 \leq W(s) \text{ for } s \in \left[ -\frac{3}{2}, -\frac{1}{2} \right] \quad \text{and} \quad 2 c_1 (1-s)^2 \leq W(s) \text{ for } s\in \left[ \frac{1}{2}, \frac{3}{2} \right].    
\end{equation} 
Define $\delta : =  \sqrt{c_1^{-1} \eta} < 1/4 $ and, letting $a:= 1-\delta $, we have 
\begin{equation} \label{eq: core energy}
    \frac{\abs{v'}^2}{2} = W(v) + H_v \geq 2 c_1 \delta^2 -\eta \geq c_1 \delta^2 \qquad \text{ on the set } \{ \abs{v} \leq a \}. 
\end{equation}
Moreover, using again the properties of the potential, since $e_v(\alpha)+ e_v(\beta) \leq \eta < 1/4 $, then we estimate $v(\alpha), v(\beta)$ by \eqref{eq: quadratic lower bound potential} and we infer that either 
$$2c_1 (1- v(\alpha))^2 \leq W(v(\alpha)) \leq \eta \quad \text{ or } \quad 2c_1 (1+ v(\alpha))^2 \leq W(v(\alpha)) \leq \eta, $$
and the same for $v(\beta)$. In any case, both $v(\alpha)$ and $v(\beta)$ are at distance at most $\delta/ \sqrt{2}$ from one of the two wells. We estimate separately the energy on $\{ \abs{v} \leq a \}$ and on the complement. 

On a connected component $J = [\ell_-, \ell_+]$ of the set $\{ \abs{v} \leq a\} $, by \eqref{eq: core energy} $v$ is strictly monotone and $v(\ell_{\pm}) \in \{ -a, a \}$. By the discussion above, $\{ \ell_-, \ell_+ \} \cap \{ \alpha, \beta\} = \emptyset$. Hence, on $J$ we have 
\begin{equation}
    \int_J e_v(t) \, dt \geq \int_J \sqrt{2 W(v(t))} \abs{v'(t)} \, dt = \int_{-a}^a \sqrt{ 2 W(t)} \, dt = : \sigma_a. 
\end{equation}
Letting $N$ be the number of connected components of $\{ \abs{v} \leq a \}$, we have 
\begin{equation} \label{eq: number of conn comp}
    N \leq \frac{K}{\sigma_a}. 
\end{equation}
To estimate the energy on $\{ \abs{v} \leq a\}$, we have 
\begin{align}
    \bigg| \int_{ \{ \abs{v} \leq a  \} } e_v(t) \, dt - \sigma N \bigg| & \leq \bigg| \int_{ \{ \abs{v} \leq a \} } \sqrt{2 W(v)} \abs{v'} \, dt - \sigma N  \bigg| + \int_{ \{ \abs{v} \leq a \}} \abs{e_v - \sqrt{2 W(v)} \abs{v'}} \, dt 
    \\ & \leq N (\sigma - \sigma_a) + \int_{ \{ \abs{v} \leq a \}} \abs{H_v(t)}\, dt, 
\end{align}
where we used
$$0 \leq e_v - \sqrt{2 W(v)} \abs{v'} = \left(\frac{\abs{v'}}{\sqrt{2}} - \sqrt{W(v)} \right)^2 \leq \abs{H_v}. $$

Now we estimate the energy on $\{\abs{v} > a\}$. Unless explicitly stated, the implicit constants in the following computations depend only on the potential $W$. On each connected component $J = (\ell_-, \ell_+)$ of the set $ \{ \abs{v}> a \}$ we estimate the energy as follows. Without loss of generality, we assume that $v \geq a$ on $J$. Multiplying the equation by $v-1$ and integrating in $J $ we have 
\begin{equation} \label{eq: one D 1}
    \int_J \left(\abs{v'}^2 + W'(v) (v-1)\right) \, ds = \bigg[ v'(v-1)\bigg]_{\ell_-}^{\ell_+} - \int_{J} r (v-1) \, ds. 
\end{equation}
Recall that at the endpoints we have $v(\ell_{\pm}) = 1-\delta$ or $\ell_- = \alpha$ or $\ell_+ = \beta$, we have $\abs{v(\ell_{\pm})-1} \lesssim \sqrt{\eta}$. Moreover, at the boundary, we have $\abs{v'}^2 = 2 H_v + 2 W(v) \lesssim \eta$. Hence, we estimate the boundary terms by 
\begin{equation}
    \bigg| \bigg[ v'(v-1)\bigg]_{\ell_-}^{\ell_+} \bigg| \lesssim \eta.  
\end{equation}
By the properties of $W$, we have  
\begin{equation} 
    \int_J W'(v) (v-1) \geq c_2 \int_J (v-1)^2, 
\end{equation}
for a suitable constant $c_2>0$ depending only on $W$. Finally, by Young's inequality and \eqref{eq: assumption smallness 1D profile}, we estimate 
\begin{equation}
    \abs{\int_J r(v-1) } \leq c_3 \eta + \frac{c_2}{2} \norm{v-1}_{L^2(J)}^2,
\end{equation}
so that the last term can be absorbed by the left hand side in \eqref{eq: one D 1}. In summary, we have shown that 
\begin{equation} \label{eq: one D 2}
    \int_J \left(\abs{v'}^2 + \frac{(v-1)^2}{2} \right) \, dt \lesssim \eta, 
\end{equation}
where the implicit constant depends only on the potential. Finally, using 
\begin{equation}
    W(s) \lesssim W'(s) (s-1),  
\end{equation}
by \eqref{eq: one D 1}, \eqref{eq: one D 2} and \eqref{eq: assumption smallness 1D profile} we estimate 
\begin{align}
    \int_J e_v(t) \, dt & \lesssim \int_J \left(\frac{\abs{v'}^2}{2} + W'(v) (v-1)\right) \lesssim \bigg| \bigg[v'(v-1) \bigg]_{\ell_-}^{\ell_+} \bigg| + \norm{r}_{L^2(J)}^2 + \norm{v-1}_{L^2(J)}^2 \lesssim \eta.  
\end{align}
Since there are at most $N+1$ nontrivial connected components of $\{ \abs{v} \geq a \}$ (recall that $N$ is the number of connected components of $ \{ \abs{v}< a \}$) we conclude that 
\begin{equation}
    \int_{ \{ \abs{v} > a \} } e_v(t) \, dt \lesssim N \eta \lesssim K \eta. 
\end{equation} 
Here we used \eqref{eq: number of conn comp} and the fact that $\sigma_a$ is uniformly bounded away from $0$ for $a > 3/4$. In conclusion, we have 
\begin{equation}
    \abs{\int_\alpha^\beta e_v(t) \, dt - \sigma N} \lesssim \int_\alpha^\beta \abs{H_v(t)} \, dt + N (\sigma -\sigma_a) + N \eta \lesssim K \eta.  
\end{equation}
\end{proof}

We finally discuss the proof of \Cref{P: selection of good points}. 

\begin{proof} [Proof of \Cref{P: selection of good points}]
Since $u_j$ is smooth, for any $z \in B_1^{n-1}$ then $u_{j,z}(\cdot) : = u_j(z, \cdot)$ satisfies
\begin{equation}
    -\eps_j u_{j,z}''(t) + \eps_j^{-1} W'(u_{j,z}(t)) = f_j (z,t) + \eps_j \Delta_z u_j(z,t) =: r_{j}(z,t) \qquad \text{in }  (-2,2). 
\end{equation}
For $z \in B_1^{n-1}$, define the following quantities 
\begin{align}
    \mathcal{E}_j (z) & = \int_{-2}^2 \mu_j (z,t) \, dt ,
    \\ R_j (z) & = \eps_j \int_{-2}^2  \abs{\nabla_z u_j (z,t)}^2 \, dt, 
    \\ B_j (z) & = \int_{(-2,-1) \cup (1,2)} \mu_j (z,t) \, dt, 
    \\ A_j (z) & = \eps_j \int_{-2}^2 \abs{r_j (z,t)}^2 \, dt 
    \\ Q_j(z) & = \int_{-2}^2 \bigg| \eps_j \frac{ |u_{j,z}'(t)|^2 }{2} - \frac{W'(u_{j,z}(t))}{\eps_j } \bigg| \, dt \leq \int_{-2}^2 \abs{\xi_j (z,t)} \, dt + \frac{R_j (z)}{2}. 
\end{align}
By the energy bound \eqref{eq:energy+variation bound}, we have 
\begin{equation}
    \sup_{j} \norm{\mathcal{E}_j}_{L^1(B_1^{n-1})} \leq M. 
\end{equation}
By \Cref{L: cons of varifold convergence} we have $T_j, B_j \to 0$ in $L^1(B_1^{n-1})$. Similarly, by \eqref{eq:energy+variation bound} and \eqref{eq: decay of tangential laplacian} we infer that $A_j \to 0 $ in $L^1(B_1^{n-1})$. Lastly, by \Cref{lem:quantitative-discrepancy} and \Cref{prop:positive-density} we have that $Q_j \to 0$ in $L^1(B_1^{n-1})$. Define 
\begin{equation}
    K := 1+ \frac{8M}{\omega_{n-1}}, \qquad d_j : = \int_{B_1^{n-1}} ( A_j + R_j + B_j + Q_j ) \, dz \to 0, \qquad \tau_j : = \eps_j + \sqrt{d_j}. 
\end{equation}
We define the set 
\begin{equation} \label{eq: good set}
    G_j : = \{ z \in B_1^{n-1} \, : \, \mathcal{E}_j(z) \leq K, \, A_j(z) + R_j(z) + B_j(z) + Q_j(z) \leq \tau_j \}. 
\end{equation}
By Chebyshev's inequality, we have 
\begin{align}
    \Leb^{n-1}(B_1^{n-1} \setminus G_j) & \leq \frac{\norm{\mathcal{E}_j}_{L^1(B_1^{n-1})}}{K} + \frac{\norm{A_j + R_j + B_j + Q_j}_{L^1(B_1^{n-1})}}{\tau_j} \leq \frac{\omega_{n-1}}{8} + \sqrt{d_j}. 
\end{align}
Therefore, for $j$ large enough we have 
\begin{equation}
    \Leb^{n-1}(G_j) \geq \frac{3}{4} \omega_{n-1}. 
\end{equation}
Hence, we fix $z \in G_j$. Since $\mathcal{E}_j(z) \leq K$, averaging on small intervals around the support of $\chi$, we find $a_- \in (-2,-1)$ and $a_+ \in (1,2)$ such that 
\begin{equation} \label{eq: good extremal}
    \spt(\chi) \subset (a_-, a_+), \qquad \sum_{\pm} \eps_j \frac{\abs{\partial_t u_j(z, a_{\pm})}^2}{2} + \frac{W(u_j(z, a_\pm))}{\eps_j} \lesssim_{\chi} K.  
\end{equation}
We show that $v(t) : = u_j(z, \eps_j t)$ satisfies the assumptions of \Cref{L: one-d energy quantization} on $(a_-/\eps_j, a_+/ \eps_j)$. we have 
    \begin{equation}
        v'' - W'(v) = \eps_j^2 \partial_{tt} u_j(z, \eps_j t) - W'(u_j (z, \eps_j t)) = - \eps_j r_j(z, \eps_j t) =: r(t) \qquad \text{on } \left(\frac{a_-}{\eps}, \frac{a_+}{\eps}\right). 
    \end{equation} 
Moreover, by \eqref{eq: good set} and \eqref{eq: good extremal}, we have 
\begin{align}
    & \int_{\frac{a_-}{\eps_j}}^{\frac{a_+}{\eps_j}} \bigg( \frac{\abs{v'}^2}{2} + W(v) \bigg) \, dt = \int_{a_-}^{a^+} \bigg( \eps_j \frac{ \abs{\partial_t u_j (z, s)}^2}{2} + \frac{W(u_j(z,t))}{\eps_j} \bigg) \, dt \leq K, 
    \\ & e_v\bigg( \frac{a_-}{\eps_j}\bigg) + e_v \bigg( \frac{a_+}{\eps_j} \bigg) + \int_{\frac{a_-}{\eps_j}}^{\frac{a_+}{\eps_j}} \bigg| \frac{\abs{v'}^2}{2} - W(v) \bigg| \, dt + \sqrt{2K} \norm{r}_{L^2 \big( \big( \frac{a_-}{\eps_j}, \frac{a_+}{\eps_j} \big) \big) } 
    \\ & \qquad \lesssim_{\chi} K \eps_j + Q_j(z) + \sqrt{2K A_j(z)} \lesssim_{M, \chi} \sqrt{\tau_j}.  
\end{align}
Recalling that $\chi \equiv 1$ on $[-1,1]$ and $\spt(\chi) \subset [a_-, a_+]$, by \Cref{L: one-d energy quantization}, we find $\eps_0$ small enough such that for $\eps_j < \eps_0$ there exists $N_j(z) \in \N$ such that 
\begin{align} 
    \abs{g_j(z) - N_j(z) \sigma} & \leq \bigg| g_j(z) - \int_{\frac{a_-}{\eps_j}}^{\frac{a_+}{\eps_j}} \left(\frac{\abs{v'}^2}{2} + W(v) \right) \, dt \bigg| + \bigg| \sigma N_j(z) - \int_{\frac{a_-}{\eps_j}}^{\frac{a_+}{\eps_j}} \bigg( \frac{\abs{v'}^2}{2} + W(v) \bigg) \, dt \bigg|
    \\ & \lesssim_{M, W, \chi} B_j (z) + \sqrt{\tau_j} \lesssim_{M, W, \chi} \sqrt{\tau_j}.   
\end{align} 
Since the estimates are uniform with respect to $z \in G_j$, the proof is concluded. 
\end{proof} 

\section{Proofs of Theorem~\ref{T: main theorem} and Theorem~\ref{T: main RS compactness}} \label{s: conclusion}

We discuss our main theorems. We begin with \Cref{T: main RS compactness} and then we show how obtain \Cref{T: main theorem}. 

\begin{proof} [Proof of \Cref{T: main RS compactness}]
Let $u_j \in H^2_{loc} (\Omega)$ be a sequence satisfying \eqref{eq:energy+variation bound} and let $V_j$ be the diffuse varifolds associated with $u_j$ via \eqref{eq:diffuse-varifold}. Assume that $V_j \weakto V$ as varifolds in $\Omega$. By \Cref{lem:approximation}, we can assume that $u_j$ is smooth in $\Omega$. By \Cref{prop:rectifiability}, we know that $V = v(\Sigma, \theta)$ is $(n-1)$-rectifiable with curvature $L^2(\norm{V}, \Omega)$ satisfying \eqref{eq:mean-curvature-bound}, $\mu_j \weakto \norm{V} = \theta \mathcal{H}^{n-1} \llcorner \Sigma$ weakly and $\xi_j \to 0$ in $L^1_{loc}(\Omega)$. It remains to prove that $V$ has multiplicity in $\sigma \N$, where $\sigma$ is defined by \eqref{eq: sigma}. This would follow immediately by \Cref{T: integrality} if $\Sigma$ is flat. In our case, we show that at $\mu$-a.e. point it is possible to modify the sequence $\{u_j\}$ with a blow up procedure producing another sequence that satisfies the assumptions of \Cref{T: integrality}. We discuss the details. 

Without passing to further subsequences, we assume that $\alpha_j \weakto \alpha$ weakly. By the differentiation theorem of Radon measures and rectifiability (see \cite{Mag12}), at $\mu$-a.e. $x \in \Sigma$ we have 
\begin{equation}
    \limsup_{r \to 0} \frac{\alpha (B_r(x))}{\mu(B_r(x))}  < \infty \qquad 
    \limsup_{r \to 0} \frac{\mu(B_r(x))}{\omega_{n-1} r^{n-1}} = \theta(x) < \infty. 
\end{equation}
Thus, at $\mu$-a.e. $x \in \Sigma$ we find $r_x, \Lambda_x> 0$ (possibly depending on $x$) such that 
\begin{equation} \label{eq: good point rectifiability}
    \mu(B_r(x)) + \alpha(B_r(x)) \leq \Lambda_x r^{n-1} \qquad \forall r \in (0, r_x). 
\end{equation}
Moreover, by rectifiability of $V$, at $\mu$-a.e. $x\in \Sigma$, there exists  $T_{x} \in \Gr(n, n-1)$ such that  
\begin{equation} \label{eq: existence tangent space}
    (\Phi_{x,r})^{\#} V \weakto \theta(x) \, v(T_x ), \qquad \text{where} \quad \Phi_{x,r}(y) = (y-x)/r. 
\end{equation} 
See \eqref{eq: image varifold} for the notation $(\Phi_{x,r})^{\#}V$. Here and in the following, it suffices to consider weak-$*$ convergence is in duality with $C_c(\text{Gr}_{n-1}(B_1))$. We point out that the weak convergence holds without passing to subsequences. We pick a point $x \in \Sigma$ such that \eqref{eq: good point rectifiability} and \eqref{eq: existence tangent space} hold. Without loss of generality, we can assume that $x = 0$ and $T_x = \text{Span}(e_1, \dots, e_{n-1}) = T$. We show that $\theta = \theta(x) \in \sigma \N $ as a consequence of \Cref{T: integrality}. To this end, modify the sequence $\{u_j\}$ to find another sequence $\{\Tilde{u}_j\}$ which satisfies the assumptions of \Cref{T: integrality}. 

The procedure is very classical and it can be summarized as follows. We pick a sequence of radii $r_j \to 0$ with $0 < r_j \leq r_{x_0}$ and such that $\eps_j / r_j \to 0$ and 
\begin{equation} \label{eq: vanishing boundary}
    \mu(\partial B_{r_j}) + \alpha(\partial B_{r_j}) = 0. 
\end{equation} 
We claim that there exists a subsequence $j(N) \to \infty$ such that $(\Phi_{r_{N}})^{\#} V_{j(N)} \weakto  \theta v(T)$ and we have the quantitative bounds
\begin{align} \label{eq: good point 1}
    \mu_{j(N)} (B_{r_N}) & \leq \mu(B_{r_N}) + r_N^{n-1}, 
    \\ \alpha_{j(N)} (B_{r_N}) & \leq \alpha  (B_{r_N}) + r_N^{n-1}.  \label{eq: good point 2}
\end{align} 
This can be done by a standard diagonal argument, that we briefly sketch. For any choice of the index $j$, we have  
\begin{equation}
    (\Phi_{r_N})^{\#} V_{j} - \theta v(T) = (\Phi_{r_N})^{\#} ( \underbrace{V_{j} - V}_{= S_{j}} ) + \underbrace{ (\Phi_{r_N})^{\#} V - \theta v(T) }_{= Z_N}. 
\end{equation}
Since $Z_N \weakto  0$ as $N\to \infty$, it suffices to find a subsequence $j(N) \to \infty$ such that $(\Phi_{r_{N}} )^{\#} S_{j(N)} \weakto  0 $. To this end, fix a countable dense set $\mathcal{D} = \{ \phi_1, \phi_2, \dots \} \subset C_c(\text{Gr}_n(B_1))$. For any $N \in \N$, we have that $(\Phi_{r_N} )^{\#}  S_j \weakto  0$ as $j \to \infty$. Thus, we find an index $j(N)$ such that 
\begin{equation}
    \abs{\langle (\Phi_{r_N} )^{\#} S_{j(N)}, \phi_i \rangle } \leq \frac{1}{N} \qquad \text{for } i = 1, \dots, N. 
\end{equation}
Simultaneously, by \eqref{eq: vanishing boundary} and the properties of the weak convergence, we can choose $j(N)$ large enough such that \eqref{eq: good point 1} and \eqref{eq: good point 2} hold (in fact the error can be made arbitrarily small). The sequence $j(N)$ can be chosen strictly increasing. Thus, we have 
\begin{equation}
    \lim_{N \to \infty} \abs{\langle (\Phi_{r_N} )^{\#} S_{j(N)}, \phi \rangle } = 0 \qquad \text{ for any } \phi \in \mathcal{D}. 
\end{equation}
Moreover, by \eqref{eq: good point 1} we estimate 
\begin{equation} \label{eq: uniform bound energy}
    \norm{ (\Phi_{r_N})^{\#} (S_{j(N)}) } (B_1) \leq 2 \frac{ \norm{V} (B_{ r_N})} {r_N^{n-1}} + 1, 
\end{equation}
which is uniformly bounded with respect to $N$ by the \eqref{eq: good point rectifiability}. Thus, the weak convergence on a dense set and a uniform bound on the mass imply weak convergence in duality with $C_c(\text{Gr}_{n-1}(B_1))$. 

We denote by $ \tilde{\eps}_N = \eps_{j(N)}/ r_N$,  $\Tilde{u}_N (x) = u_{\eps_{j(N)}} (r_N x)$ for $x \in B_1$ and $\Tilde{V}_N$ the diffuse varifolds associated to $\Tilde{u}_N$. We claim that sequence $\{\Tilde{u}_N\}$ satisfies the assumptions of \Cref{T: integrality} with $\Tilde{V}_N \weakto \theta v(T)$. Therefore, by \Cref{T: integrality} we conclude that $\theta \in \sigma \N$. 

Since $\{\eps_j\}$ is decreasing and $\eps_N / r_N \to 0$, then $ \tilde{\eps}_N \to 0$. We claim that 
\begin{equation}
    \Tilde{V}_N = (\Phi_{r_N})^{\#} V_{j(N)} \qquad \text{as varifolds in $B_1$}. 
\end{equation}
Indeed, for any test function $\phi \in C_c(\Gr_{n-1}(B_1))$ we have 
\begin{align}
    \langle (\Phi_{r_N})^{\#} V_{j(N)}, \phi \rangle & = \frac{1}{r_N^{n-1}} \int_{B_{r_N}} \phi \bigg(\frac{x}{r_N} , (\nabla u_{j(N)}(x))^\perp \bigg) \eps_{j(N)} \abs{\nabla u_{j(N)} (x)}^2 \, dx
    \\ & = \int_{B_1} \phi\left(y , (\nabla \Tilde{u}_N (y) )^\perp \right) \Tilde{\eps}_{j(N)} \abs{\nabla \Tilde{u}_{j(N)} (y)}^2 \, dy = \langle \Tilde{V}_{N}, \phi \rangle. 
\end{align} 
In particular, $\Tilde{V}_N \weakto  \theta v(T)$ in duality with $C_c(\Gr_{n-1}(B_1))$. Moreover, for a.e. $y \in B_1$ we have
\begin{align}
    - \Tilde{\eps}_N \Delta \Tilde{u}_N (y) + \frac{W'(\Tilde{u}_N(y))}{\Tilde{\eps}_N} & = r_N \left( - \eps_{j(N)} \Delta u_{j(N)}(r_N y) + \frac{W'(u_{j(N)}(r_N y))}{\eps_{j(N)}} \right) 
    \\ & = r_N f_{j(N)} (r_N y) =: \Tilde{f}_N(y).
\end{align}
By \eqref{eq: good point 1}, \eqref{eq: good point 2} and \eqref{eq: good point rectifiability}, we estimate 
\begin{equation}
    \int_{B_1} \left( \Tilde{\eps}_N\frac{\abs{\nabla \Tilde{u}_N}^2}{2} + \frac{W(\Tilde{u}_N)}{\Tilde{\eps}_N} +  \frac{\Tilde{f}_N^2 }{\Tilde{\eps}_N} \right) dx = \frac{\mu_{j(N)}(B_{r_N}) + r_N^2 \alpha_{j(N)} (B_{r_N}) } {r_N^{n-1}} \leq (\Lambda_x +1) ( r_N^2+1). 
\end{equation}
Thus $\{\tilde{u}_N\}$ satisfies the uniform bound needed to invoke \Cref{T: integrality}.
\end{proof}

We conclude showing the proof of \Cref{T: main theorem}. 

\begin{proof} [Proof of \Cref{T: main theorem}]
Let $E\subset \R^n$ be a smooth bounded open set. Let $u_\eps \to \chi_E$ almost everywhere with equibounded energies $E_\eps(u_\eps, \Omega)$, where $\Omega \subset \R^n$ is any open set. We find an infinitesimal sequence $\{ \eps_j \} \subset (0, +\infty)$ that achieves the liminf at the left hand side in \eqref{eq:liminf-geometrico}, which can be assumed to be finite. Hence, upon passing to subsequences, we have $u_{\eps_j} = u_j \in H^2_{loc}(\Omega)$ (see \cite[Lemma 3.2.1]{Picenni2019}) and the uniform bound \eqref{eq:energy+variation bound} holds.

Let $V_j$ be the diffuse varifold associated to $u_j$ as in \eqref{eq:diffuse-varifold}. Upon passing to further subsequences, by \Cref{L: compactness of varifolds}, we can assume that $V_j \weakto V$ weakly as varifolds in $\Omega$. By \Cref{T: main RS compactness}, $V$ is $(n-1)$-rectifiable with integer multiplicity and \eqref{eq:mean-curvature-bound} holds. Moreover, by \Cref{prop:rectifiability}, we also have that $\mu_j \weakto \norm{V}$ and $\xi_j \to 0$ in $L^1_{\rm loc}(\Omega)$. 

To conclude, it suffices to show that 
\begin{equation} 
    \sigma \int_{\Omega \cap \partial E} \abs{H_{\partial E} }^2 \, d \mathcal{H}^{n-1} \leq \int_{\Omega} \abs{H_V}^2 \, d \norm{V}. 
\end{equation}
This follows by the locality of the curvature proved by Sch\"atzle \cite[Corollary 4.3]{S09}. To this end, we show that 
\begin{equation} \label{eq:mu leq V}
    \mathcal{H}^{n-1} \llcorner \partial E \leq \sigma^{-1} \norm{V} \qquad \text{as measures on $\Omega$. }
\end{equation}
Fix a nonnegative text function $\phi \in C_c(\Omega)$. By the Modica--Mortola's trick we have 
\[
        \int_\Omega \bigg(\frac{\eps_j}{2} |\nabla u_j|^2 + \frac{W(u_j)}{\eps_j} \bigg) \varphi \, dx \ge 
        \int_\Omega |\nabla u_j| \sqrt{2 W(u_j)} \varphi \, dx
        \ge
        \bigg|\int_\Omega \nabla (\Phi \circ u_j) \varphi \, dx \bigg|, 
    \]
where we define $\Phi(s) = \int_{-1}^s \sqrt{2 W(t)} \, dt$. By the uniform energy bound we have that $ \Phi\circ u_j \to \sigma \mathds{1}_E$ weakly in $BV_{loc}(\Omega)$.  Hence, taking the limit as $j \to \infty$ we find 
\[
        \liminf_{\eps \to 0^+} \int_\Omega \bigg(\frac{\eps}{2} |\nabla u_\eps|^2 + \frac{W(u_\eps)}{\eps} \bigg) \varphi \, dx 
        \ge
        \lim_{j \to \infty } \int_\Omega \abs{\nabla (\Phi \circ u_j)} \varphi \, dx 
        \ge
        \sigma \int_{\partial E \cap \Omega} \varphi \, d \mathcal{H}^{n-1}.
    \]   
Recalling that $\xi_j \to 0$ in $L^1_{loc}(\Omega)$ and $\norm{V_j} =  \mu_j + \xi_j$, we obtain \eqref{eq:mu leq V}. 
\end{proof}

\nocite{*}
\printbibliography

@article{All72,
  author  = {Allard, William K.},
  title   = {On the first variation of a varifold},
  journal = {Ann. of Math. (2)},
  volume  = {95},
  year    = {1972},
  pages   = {417--491}
}

@incollection{All86,
  author    = {Allard, William K.},
  title     = {An integrality theorem and a regularity theorem for surfaces whose first variation with respect to a parametric elliptic integrand is controlled},
  booktitle = {Geometric measure theory and the calculus of variations ({Arcata, Calif.}, 1984)},
  series    = {Proc. Sympos. Pure Math.},
  volume    = {44},
  publisher = {Amer. Math. Soc.},
  address   = {Providence, RI},
  year      = {1986},
  pages     = {1--28}
}

@article{AC79,
  author  = {Allen, Samuel M. and Cahn, John W.},
  title   = {A microscopic theory for antiphase boundary motion and its application to antiphase domain coarsening},
  journal = {Acta Metall.},
  volume  = {27},
  number  = {6},
  year    = {1979},
  pages   = {1085--1095}
}

@article{BelMu,
  author  = {Bellettini, Giovanni and Mugnai, Luca},
  title   = {Approximation of {Helfrich}'s functional via diffuse interfaces},
  journal = {SIAM J. Math. Anal.},
  volume  = {42},
  number  = {6},
  year    = {2010},
  pages   = {2402--2433}
}

@article{BNN15,
  author  = {Bellettini, Giovanni and Nayam, Al-Hassem and Novaga, Matteo},
  title   = {{$\Gamma$}-type estimates for the one-dimensional {Allen--Cahn}'s action},
  journal = {Asymptot. Anal.},
  volume  = {94},
  number  = {1--2},
  year    = {2015},
  pages   = {161--185}
}

@incollection{BP93,
  author    = {Bellettini, Giovanni and Paolini, Maurizio},
  title     = {Approssimazione variazionale di funzionali con curvatura},
  booktitle = {Seminario di Analisi Matematica, Dipartimento di Matematica dell'Universit{\`a} di Bologna},
  publisher = {Tecnoprint},
  address   = {Bologna},
  year      = {1993},
  pages     = {87--97}
}

@book{Brez11,
  author    = {Brezis, Haim},
  title     = {Functional analysis, {Sobolev} spaces and partial differential equations},
  series    = {Universitext},
  publisher = {Springer},
  address   = {New York},
  year      = {2011},
  pagetotal = {xiv+599}
}

@article{Chen96,
  author  = {Chen, Xinfu},
  title   = {Global asymptotic limit of solutions of the {Cahn--Hilliard} equation},
  journal = {J. Differential Geom.},
  volume  = {44},
  number  = {2},
  year    = {1996},
  pages   = {262--311}
}

@incollection{DG91,
  author    = {De Giorgi, Ennio},
  title     = {Some remarks on {Gamma}-convergence and least squares method},
  booktitle = {Composite Media and Homogenization Theory (Trieste, 1990)},
  series    = {Progr. Nonlinear Differential Equations Appl.},
  volume    = {5},
  publisher = {Birkh{\"a}user Boston},
  address   = {Boston, MA},
  year      = {1991},
  pages     = {135--142}
}

@article{DF75,
  author  = {{De Giorgi}, Ennio and Franzoni, Tullio},
  title   = {Su un tipo di convergenza variazionale},
  journal = {Atti Accad. Naz. Lincei Rend. Cl. Sci. Fis. Mat. Natur. (8)},
  volume  = {58},
  number  = {6},
  year    = {1975},
  pages   = {842--850}
}

@article{BFP23,
  author  = {Bellettini, Giovanni and Freguglia, Mattia and Picenni, Nicola},
  title   = {On a conjecture of {De Giorgi} about the phase-field approximation of the {Willmore} functional},
  journal = {Arch. Ration. Mech. Anal.},
  volume  = {247},
  number  = {3},
  year    = {2023},
  pages   = {Paper No.~39},
}

@article{CFI25,
  author  = {Chan, Hardy and Freguglia, Mattia and Inversi, Marco},
  title   = {{$\Gamma$}-limsup estimate for a nonlocal approximation of the {Willmore} functional},
  journal = {Calc. Var. Partial Differential Equations},
  volume  = {64},
  number  = {6},
  year    = {2025},
  pages   = {Paper No.~181},
}

@article{CDFIV26,
  author  = {Chan, Hardy and Dipierro, Serena and Freguglia, Mattia and Inversi, Marco and Valdinoci, Enrico},
  title   = {{$\Gamma$}-convergence for higher-order nonlocal phase transitions},
  journal = {Adv. Calc. Var.},
  year    = {2026},
}

@article{Sat08,
  author  = {Sato, Norifumi},
  title   = {A simple proof of convergence of the {Allen--Cahn} equation to {Brakke}'s motion by mean curvature},
  journal = {Indiana Univ. Math. J.},
  year    = {2008},
  volume  = {57},
  number  = {4},
  pages   = {1743--1752},
}

@article{Ilm93,
  author  = {Ilmanen, Tom},
  title   = {Convergence of the {Allen--Cahn} equation to {Brakke}'s motion by mean curvature},
  journal = {J. Differential Geom.},
  year    = {1993},
  volume  = {38},
  number  = {2},
  pages   = {417--461},
}

@article{DePDeRGh18,
  author  = {{De Philippis}, Guido and {De Rosa}, Antonio and Ghiraldin, Francesco},
  title   = {Rectifiability of varifolds with locally bounded first variation with respect to anisotropic surface energies},
  journal = {Comm. Pure Appl. Math.},
  volume  = {71},
  number  = {6},
  year    = {2018},
  pages   = {1123--1148}
}

@article{FLS20,
  author  = {Fischer, Julian and Laux, Tim and Simon, Theresa M.},
  title   = {Convergence rates of the {Allen--Cahn} equation to mean curvature flow: a short proof based on relative entropies},
  journal = {SIAM J. Math. Anal.},
  volume  = {52},
  number  = {6},
  year    = {2020},
  pages   = {6222--6233}
}

@book{Gilbarg-Trudinger,
  author    = {Gilbarg, David and Trudinger, Neil S.},
  title     = {Elliptic partial differential equations of second order},
  series    = {Classics in Mathematics},
  publisher = {Springer-Verlag},
  address   = {Berlin},
  year      = {2001},
  pagetotal = {xiv+517}
}

@book{Graf14,
  author    = {Grafakos, Loukas},
  title     = {Classical {Fourier} analysis},
  edition   = {Third},
  series    = {Graduate Texts in Mathematics},
  volume    = {249},
  publisher = {Springer},
  address   = {New York},
  year      = {2014},
  pagetotal = {xviii+638}
}

@article{Gua18,
  author  = {Guaraco, Marco A. M.},
  title   = {Min-max for phase transitions and the existence of embedded minimal hypersurfaces},
  journal = {J. Differential Geom.},
  volume  = {108},
  number  = {1},
  year    = {2018},
  pages   = {91--133}
}

@incollection{Hut2,
  author    = {Hutchinson, John E.},
  title     = {{$C^{1,\alpha}$} multiple function regularity and tangent cone behaviour for varifolds with second fundamental form in {$L^p$}},
  booktitle = {Geometric measure theory and the calculus of variations ({Arcata, Calif.}, 1984)},
  series    = {Proc. Sympos. Pure Math.},
  volume    = {44},
  publisher = {Amer. Math. Soc.},
  address   = {Providence, RI},
  year      = {1986},
  pages     = {281--306}
}

@article{Hut1,
  author  = {Hutchinson, John E.},
  title   = {Second fundamental form for varifolds and the existence of surfaces minimising curvature},
  journal = {Indiana Univ. Math. J.},
  volume  = {35},
  number  = {1},
  year    = {1986},
  pages   = {45--71}
}

@article{HutTon,
  author  = {Hutchinson, John E. and Tonegawa, Yoshihiro},
  title   = {Convergence of phase interfaces in the {van der Waals--Cahn--Hilliard} theory},
  journal = {Calc. Var. Partial Differential Equations},
  volume  = {10},
  number  = {1},
  year    = {2000},
  pages   = {49--84}
}

@article{LM89,
  author  = {Luckhaus, Stephan and Modica, Luciano},
  title   = {The {Gibbs--Thompson} relation within the gradient theory of phase transitions},
  journal = {Arch. Rational Mech. Anal.},
  volume  = {107},
  number  = {1},
  year    = {1989},
  pages   = {71--83}
}

@book{Mag12,
  author    = {Maggi, Francesco},
  title     = {Sets of finite perimeter and geometric variational problems: an introduction to geometric measure theory},
  series    = {Cambridge Studies in Advanced Mathematics},
  volume    = {135},
  publisher = {Cambridge University Press},
  address   = {Cambridge},
  year      = {2012},
  pagetotal = {xx+454}
}

@misc{MZ24,
  author        = {Mazurowski, Liam and Zhou, Xin},
  title         = {Infinitely many half-volume constant mean curvature hypersurfaces via min-max theory},
  year          = {2024},
  %howpublished  = {arXiv:2405.00595},
  eprint        = {2405.00595},
  archivePrefix = {arXiv},
  primaryClass  = {math.DG},
  note          = {to appear in J. Differential Geom.}
}

@article{Modica85,
  author  = {Modica, Luciano},
  title   = {A gradient bound and a {Liouville} theorem for nonlinear {Poisson} equations},
  journal = {Comm. Pure Appl. Math.},
  volume  = {38},
  number  = {5},
  year    = {1985},
  pages   = {679--684}
}

@article{Mod87,
  author  = {Modica, Luciano},
  title   = {The gradient theory of phase transitions and the minimal interface criterion},
  journal = {Arch. Rational Mech. Anal.},
  volume  = {98},
  number  = {2},
  year    = {1987},
  pages   = {123--142}
}

@article{MM77,
  author  = {Modica, Luciano and Mortola, Stefano},
  title   = {Un esempio di {$\Gamma^-$}-convergenza},
  journal = {Boll. Un. Mat. Ital. B (5)},
  volume  = {14},
  number  = {1},
  year    = {1977},
  pages   = {285--299}
}

@article{NaTo07,
  author  = {Nagase, Yuko and Tonegawa, Yoshihiro},
  title   = {A singular perturbation problem with integral curvature bound},
  journal = {Hiroshima Math. J.},
  volume  = {37},
  number  = {3},
  year    = {2007},
  pages   = {455--489}
}

@article{NuWa23,
  author  = {Nguyen, Huy The and Wang, Shengwen},
  title   = {Quantization of the energy for the inhomogeneous {Allen--Cahn} mean curvature},
  journal = {Math. Ann.},
  volume  = {390},
  number  = {4},
  year    = {2024},
  pages   = {6399--6457}
}

@mastersthesis{Picenni2019,
  author = {Picenni, Nicola},
  title  = {Mean curvature motion as a curve of maximal slope -- {The} radial case},
  school = {Universit{\`a} di Pisa},
  year   = {2019}
}

@article{PS21,
  author  = {Pigati, Alessandro and Stern, Daniel},
  title   = {Minimal submanifolds from the abelian {Higgs} model},
  journal = {Invent. Math.},
  volume  = {223},
  number  = {3},
  year    = {2021},
  pages   = {1027--1095}
}

@article{RoSc06,
  author  = {R{\"o}ger, Matthias and Sch{\"a}tzle, Reiner},
  title   = {On a modified conjecture of {De Giorgi}},
  journal = {Math. Z.},
  volume  = {254},
  number  = {4},
  year    = {2006},
  pages   = {675--714}
}

@article{S09,
  author  = {Sch{\"a}tzle, Reiner},
  title   = {Lower semicontinuity of the {Willmore} functional for currents},
  journal = {J. Differential Geom.},
  volume  = {81},
  number  = {2},
  year    = {2009},
  pages   = {437--456}
}

@book{Sim83,
  author    = {Simon, Leon},
  title     = {Lectures on Geometric Measure Theory},
  series    = {Proceedings of the Centre for Mathematical Analysis, Australian National University},
  volume    = {3},
  publisher = {Australian National University, Centre for Mathematical Analysis},
  address   = {Canberra},
  year      = {1983},
  pagetotal = {vii+272}
}

@article{Ton2,
  author  = {Tonegawa, Yoshihiro},
  title   = {Phase field model with a variable chemical potential},
  journal = {Proc. Roy. Soc. Edinburgh Sect. A},
  volume  = {132},
  number  = {4},
  year    = {2002},
  pages   = {993--1019}
}

@article{Ton3,
  author  = {Tonegawa, Yoshihiro},
  title   = {A diffused interface whose chemical potential lies in a {Sobolev} space},
  journal = {Ann. Sc. Norm. Super. Pisa Cl. Sci. (5)},
  volume  = {4},
  number  = {3},
  year    = {2005},
  pages   = {487--510}
}

@article{Ton1,
  author  = {Tonegawa, Yoshihiro},
  title   = {On stable critical points for a singular perturbation problem},
  journal = {Comm. Anal. Geom.},
  volume  = {13},
  number  = {2},
  year    = {2005},
  pages   = {439--459}
}

@article{TW12,
  author  = {Tonegawa, Yoshihiro and Wickramasekera, Neshan},
  title   = {Stable phase interfaces in the {van der Waals--Cahn--Hilliard} theory},
  journal = {J. Reine Angew. Math.},
  volume  = {668},
  year    = {2012},
  pages   = {191--210}
}

@article{KWang,
  author  = {Wang, Kelei},
  title   = {Some remarks on the structure of finite {Morse} index solutions to the {Allen--Cahn} equation in {$\mathbb{R}^2$}},
  journal = {NoDEA Nonlinear Differential Equations Appl.},
  volume  = {24},
  number  = {5},
  year    = {2017},
  pages   = {Paper No. 58, 17}
}

@article{Wic14,
  author  = {Wickramasekera, Neshan},
  title   = {A general regularity theory for stable codimension {$1$} integral varifolds},
  journal = {Ann. of Math. (2)},
  volume  = {179},
  number  = {3},
  year    = {2014},
  pages   = {843--1007}
}

\end{document}